\documentclass[11pt]{amsart}
\usepackage[margin=1.15in]{geometry}
\usepackage[hidelinks]{hyperref}
\newtheorem{theorem}{Theorem}
\newtheorem{lemma}[theorem]{Lemma}
\newtheorem{corollary}{Corollary}[section]
\theoremstyle{remark}

\DeclareMathOperator{\diver}{div}
\DeclareMathOperator{\dist}{dist}
\begin{document}
\title[Propagation of smallness for gradients]{Propagation of smallness for gradients from sets of dimension greater than \(n-2\)}
\author{Long Teng, Zhiwei Wang, Jiuyi Zhu}
\address{Department of Mathematics, Louisiana State University, Baton Rouge, LA, USA}
\hypersetup{
  pdftitle={Propagation of smallness for gradients from sets of dimension greater than n-2},
  pdfauthor={Long Teng, Zhiwei Wang, Jiuyi Zhu}
}
\begin{abstract}
Let \(u\in H^1_{\mathrm{loc}}(B_5)\) be a real weak solution of
\(\diver(A\nabla u)=0\) in \(B_5\subset\mathbb R^n\), \(n\ge3\),
where \(A\) is symmetric, uniformly elliptic, and Lipschitz. Suppose
that \(E\subset B_4\) satisfies \(\mathcal H^s_\infty(E)\ge m>0\)
for some \(n-2<s\le n\) and \(\dist(E,\partial B_4)\ge\rho>0\).
We prove the propagation of smallness estimate
\[
 \sup_{B_1}|\nabla u|
 \le C\bigl(\sup_E|\nabla u|\bigr)^\gamma
       \bigl(\sup_{B_4}|\nabla u|\bigr)^{1-\gamma},
\]
where \(C>0\) and \(0<\gamma<1\) depend only on \(n,s,m,\rho\)
and the ellipticity and Lipschitz bounds for \(A\).
The threshold \(s>n-2\) is sharp. The proof combines an annular Carleman
estimate with a count of subcubes of nearly maximal frequency. We use
this count and the Hausdorff content of \(E\) to select a nested
sequence of cubes along which the sum of the frequencies is controlled
by the initial frequency.
\end{abstract}
\maketitle

\section*{Introduction}
Write \(B_r(x)=\{y\in\mathbb R^n:|y-x|<r\}\) and \(B_r=B_r(0)\).
Suppose that \(u\) solves a uniformly elliptic equation in \(B_5\) and
that \(\sup_{B_4}|\nabla u|=1\). If \(|\nabla u|\le\eta\) on a set
\(E\subset B_4\) of zero Lebesgue measure at positive distance from
\(\partial B_4\), how small must the gradient be on \(B_1\)?
A bound of the form \(C\eta^\gamma\), with
\(\gamma>0\) independent of \(u\), quantifies the uniqueness assertion
that a solution whose gradient vanishes on \(E\) must be constant.
The question is how large \(E\) must be for such a bound to hold.

The harmonic polynomial \(u(x)=x_1x_2\) illustrates the role of dimension.
It vanishes on each of the hyperplanes \(x_1=0\) and \(x_2=0\), and its
gradient \((x_2,x_1,0,\ldots,0)\) vanishes on their intersection.
An \((n-2)\)-dimensional disk in that intersection has positive
\((n-2)\)-dimensional Hausdorff content. Thus observations of the gradient
on such a disk are compatible with a nonconstant solution. We prove that
a lower bound on the \(s\)-dimensional content of \(E\), for any \(s>n-2\),
suffices for a power estimate for divergence-form equations with Lipschitz
leading coefficients.

Let \(n\ge3\), \(0<\lambda\le1\), and \(L\ge0\). We consider real weak
solutions \(u\in H^1_{\mathrm{loc}}(B_5)\) of
\begin{equation}\label{eq:equation}
 \begin{gathered}
 D_j(a_{ij}D_i u)=0\quad\text{in }B_5,\qquad
 A=(a_{ij})=A^{\mathsf T},\\
 \lambda I\le A\le\lambda^{-1}I,\qquad
 |A(x)-A(y)|\le L|x-y|\quad (x,y\in B_5).
 \end{gathered}
\end{equation}
Here \(D_i=\partial/\partial x_i\), repeated indices are summed from
\(1\) to \(n\), and \(|A|\) denotes the operator norm. By interior
regularity \cite[\S3.4]{HL}, we may take \(u\) to be its
\(C^{1,\alpha}_{\mathrm{loc}}(B_5)\) representative for some
\(0<\alpha<1\). In particular, \(\nabla u\) is continuous on
\(\overline B_4\subset B_5\), so \(\sup_{B_4}|\nabla u|<\infty\).
For \(s>0\), set
\begin{equation}\label{eq:content}
 \mathcal H^s_\infty(E)=\inf\left\{\sum_i r_i^s:
                       E\subset\bigcup_i B_{r_i}(x_i)\right\}.
\end{equation}
\begin{theorem}\label{thm:main}
Fix \(n-2<s\le n\), \(m>0\), and \(0<\rho\le3\). Suppose that
\begin{equation}\label{eq:sets}
 E\subset B_4,\qquad \mathcal H^s_\infty(E)\ge m,\qquad
 \dist(E,\partial B_4)\ge\rho .
\end{equation}
There exist \(C>0\) and \(0<\gamma<1\), depending only on
\(n,\lambda,L,s,m,\rho\), such that every solution of \eqref{eq:equation} satisfies
\begin{equation}\label{eq:main}
 \sup_{B_1}|\nabla u|
 \le C\bigl(\sup_E|\nabla u|\bigr)^\gamma
       \bigl(\sup_{B_4}|\nabla u|\bigr)^{1-\gamma}.
\end{equation}
If \(\nabla u=0\) on \(E\), then \(u\) is constant in \(B_4\).
\end{theorem}

In particular, if \(E\subset B_1\), one may take \(\rho=3\), and the
constants depend only on \(n,\lambda,L,s,m\).

Nadirashvili \cite[Theorem~1]{Nad} and Vessella \cite{Ve} obtained
quantitative continuation estimates for scalar solutions from interior
sets of positive Lebesgue measure. For harmonic gradients, Malinnikova
obtained a power estimate from compact subsets of
a hyperplane having positive Riesz capacity of order \(n-2+\delta\) for
some \(\delta>0\) \cite{Mal}. For elliptic equations with Lipschitz leading
coefficients, Logunov and Malinnikova proved power estimates from general
sets of Hausdorff dimension greater than \(n-1\) for the solution, and
greater than \(n-1-c_n\) for its gradient, with \(c_n>0\) depending only
on the dimension \cite{LM}. They asked whether the gradient estimate
holds for each \(s>n-2\), with uniform constants when \(s\), the operator
bounds, the domain, the interior distances and the content lower bound are fixed
\cite[Question~1 in \S1.6]{LM}.

In dimension two, Foster proved a power estimate for harmonic gradients
on surfaces with Lipschitz metrics when the observation set has positive
\(\delta\)-dimensional content for any \(\delta>0\) \cite{Fo}. Y.~Zhu
proved the corresponding estimate for planar divergence-form equations
with H\"older continuous coefficients
\cite[Theorem~1.2]{YZ}. In higher dimensions, Foster and Gallegos proved
the power estimate for harmonic gradients on arbitrary sets of positive
\((n-2+\delta)\)-dimensional content \cite[Theorem~1]{FG}.
For Lipschitz leading coefficients, the argument of Foster and
Gallegos \cite[Corollary~3, (6)]{FG} gives a stretched-exponential
rate. Suppose that \(\sup_{B_1}|\nabla u|=1\), \(E\subset B_{1/2}\),
and \(\mathcal H^{n-2+\delta}_\infty(E)>m>0\) for some \(\delta>0\).
Including a multiplicative constant for the full range \(0<\eta\le1\),
we write the estimate as
\[
 \sup_{B_{1/2}}|\nabla u|
 \le C\exp\!\left[-c\bigl(\log(1/\eta)\bigr)^{1/3}\right],
 \qquad \eta=\sup_E|\nabla u| .
\]
Theorem~\ref{thm:main} gives a power bound on \(B_1\) in the same
range of dimensions for solutions of \eqref{eq:equation} in \(B_5\).
It answers the question of Logunov and Malinnikova in this local form.


The geometry of the critical set suggests how to approach the estimate.
For smooth coefficients, Hardt, M.~Hoffmann-Ostenhof, T.~Hoffmann-Ostenhof
and Nadirashvili proved that the critical set of a nonconstant solution
of \eqref{eq:equation} has locally finite \((n-2)\)-dimensional Hausdorff
measure \cite{HHHN}. For Lipschitz leading coefficients, Naber and
Valtorta \cite[Theorem~1.1 and Remark~1.2]{NV} proved the sharp local
Minkowski estimate for the critical set and its effective version.
Under a fixed frequency bound, the volume of the \(r\)-neighborhood
of the critical set in a fixed interior ball is \(O(r^2)\) as
\(r\downarrow0\). In particular, the critical set of a nonconstant
solution has locally finite \((n-2)\)-dimensional Hausdorff measure
and hence zero \(s\)-dimensional Hausdorff content for every \(s>n-2\).
This yields the qualitative uniqueness assertion in
Theorem~\ref{thm:main}. Our proof of the power estimate
\eqref{eq:main} is independent of this volume bound.

\smallskip\noindent\textbf{Outline of the proof.}
For a nonconstant solution, write \(g=|\nabla u|\), normalize
\(\sup_{B_4}g=1\), and set
\(\Lambda=1+\log(1/\sup_{B_1}g)\). To prove Theorem~\ref{thm:main},
it suffices to find one point \(x\in E\) such that
\(g(x)\ge e^{-C\Lambda}\). We locate this point in three steps.

\smallskip\noindent\emph{1. Frequency at the vertices of a simplex.}
Following Garofalo and Lin \cite{GL}, we use the frequency \(N(p,r)\)
of \(u-u(p)\) in coordinates that normalize \(A\) at \(p\).
Lemma~\ref{lem:flat} shows that the frequencies at the vertices of a
quantitatively nondegenerate \((n-1)\)-simplex cannot all stay close
to the same large value throughout a fixed range of radii. Indeed,
in directions toward another vertex, changing centers shortens the
radius needed to reach a given point. At high frequency this gives
an exponential gain where we place the derivatives of the angular
cutoff. The Carleman estimate of Lemma~\ref{lem:carleman} then gives
an upper bound for the weighted mass that contradicts the lower bound
from the height. A compactness argument extends the simplex lemma
down to frequency \(3/2\) (Corollary~\ref{cor:threshold}).

\smallskip\noindent\emph{2. Selecting a nested sequence of cubes.}
Let \(N(Q)\) be the cube frequency in \eqref{eq:cube-frequency}.
In each subcube whose frequency is close to \(N(Q)\), we choose
a point where the corrected frequency at the scale of that subcube
is also close to \(N(Q)\). At each intermediate scale where the
simplex lemma applies, the chosen points in a given cube lie near
a single affine \((n-2)\)-plane.
Following the counting argument of \cite{Lo,LM}, we deduce that when
\(N(Q)\ge3/2\), at most \(a_m^d\) of the \(a_m^n\) children of \(Q\)
have nearly maximal frequency, with \(n-2<d<s\)
(Lemma~\ref{lem:count}). The strict inequality \(d<s\) allows us to
compare this count with the relative content
\(D(Q)=\mathcal H^s_\infty(E\cap Q)/\ell(Q)^s\).
Starting from a cube \(Q_0\) with \(D(Q_0)\) bounded below, we choose
at each step a child of positive content on which \(N(Q)^p/D(Q)\)
decreases by at least a factor of two for a fixed \(p>1\).
Lemma~\ref{lem:chain} thus gives nested cubes
\(Q_0\supset\cdots\supset Q_k\) satisfying
\[
 N(Q_k)<\tfrac32,\qquad
 \sum_{j=0}^{k-1}N(Q_j)\le C N(Q_0).
\]

\smallskip\noindent\emph{3. Recovering the gradient at one point.}
Choose \(x\in E\cap Q_k\) and put \(r_j=\ell(Q_j)\).
At the initial scale, \eqref{eq:macro} gives \(N(Q_0)\le C\Lambda\)
and \(H(x,r_0)^{1/2}\ge e^{-C\Lambda}\). Keeping \(x\) fixed, we
telescope the height ratios over the successive scales. The frequency
sum bounds the total logarithmic loss by \(C\Lambda\), so
\(H(x,r_k)^{1/2}\ge e^{-C\Lambda}\). Since \(N(x,r_k)<3/2\),
Lemma~\ref{lem:low-gradient} gives
\(g(x)\ge c H(x,r_k)^{1/2}/r_k\ge e^{-C\Lambda}\).
Substituting the definition of \(\Lambda\) and undoing the
normalization yields \eqref{eq:main}.

\smallskip\noindent\textbf{Organization of the paper.}
Section~\ref{sec:simplex} proves the simplex lemma for the frequency.
In Section~\ref{sec:cubes} we use this lemma to count subcubes of
nearly maximal frequency and to construct a nested sequence of cubes
meeting \(E\). Section~\ref{sec:gradient} uses this sequence to prove
Theorem~\ref{thm:main}. In Section~\ref{sec:carleman} we prove the
Carleman estimate on an annular sector used in the proof of the
simplex lemma.
Appendix~\ref{sec:frequency} introduces the frequency function,
proves its almost monotonicity, and derives the height estimates.
Appendix~\ref{app:compactness} gives the compactness arguments for
the frequency threshold and the gradient bound at the stopping scale.

\section{A simplex lemma for the frequency}\label{sec:simplex}

We use the normalizing matrix \(J_p=A(p)^{1/2}\), the height \(H(p,r)\),
and the frequency \(N(p,r)\) defined in
\eqref{eq:coordinates}--\eqref{eq:frequency} of Appendix~\ref{sec:frequency}.
The proof of the simplex lemma uses the Carleman estimate of
Lemma~\ref{lem:carleman}, stated and proved in Section~\ref{sec:carleman}.

\begin{lemma}\label{lem:flat}
For every \(\sigma>0\) there are constants \(a_1>1\), \(h_0>0\),
\(\delta\in(0,1)\), and \(\Lambda_0\ge1\), depending only on
\(n,\lambda,L,\sigma\), with the following property.
Let \(u\) be a nonconstant solution of \eqref{eq:equation}. Suppose that
\(h>0\) and \(p_0,\ldots,p_{n-1}\in B_4\) satisfy
\begin{equation}\label{eq:simplex}
 \max_{i,j}|p_i-p_j|\le\sqrt n\,h,\qquad
 \mathcal H^{n-1}\bigl(\operatorname{conv}\{p_0,\ldots,p_{n-1}\}\bigr)
 \ge \sigma h^{n-1}
\end{equation}
and
\begin{equation}\label{eq:simplex-balls}
 h\le h_0,\qquad
 p_i+J_{p_i}\overline B_{a_1h}\subset B_4
 \quad(0\le i\le n-1).
\end{equation}

Let \(\Lambda\ge\Lambda_0\). If
\[
 N(p_i,r)\le\Lambda
 \qquad\text{for every }i\in\{0,\ldots,n-1\}\text{ and every }r\in[h,a_1h],
\]
then there exist \(i_*\in\{0,\ldots,n-1\}\) and \(r_*\in[h,a_1h]\) such that
\[
 N(p_{i_*},r_*)<(1-\delta)\Lambda .
\]
\end{lemma}

\smallskip\noindent\emph{Idea of the proof.}
To see why the dimension of the simplex matters, consider first the
Laplacian. Suppose that \(P\) is a nonconstant harmonic polynomial and
that \(P(x)-P(p_i)\) is homogeneous of the same degree \(m\ge2\) about
each vertex \(p_i\). Euler's identity gives
\((x-p_i)\cdot\nabla P(x)=m(P(x)-P(p_i))\), so the frequency at each
vertex is \(m\) by \eqref{eq:frequency} and \eqref{eq:flux}. Subtracting
the identity at \(p_i\) from the one at \(p_0\) gives
\[
 (p_i-p_0)\cdot\nabla P(x)=m\bigl(P(p_i)-P(p_0)\bigr).
\]
The right-hand side vanishes, as we see by setting \(x=p_0\) and using
\(\nabla P(p_0)=0\) since \(m\ge2\). Thus \(P\) is constant along each
of the \(n-1\) independent edge directions. It depends on only one
variable, so harmonicity forces it to be affine, contradicting \(m\ge2\).

For Lipschitz coefficients, suppose the frequency stays close to a
large value \(\Lambda\) at every vertex. Choose a vertex of maximal
height at radius \(r_0\). In directions toward another vertex,
changing centers shortens the radius needed to reach the same point.
By \eqref{eq:height-growth}, this makes the angular cutoff error
exponentially small when we place the cutoff transition in those
directions. The radial weight cancels the main growth and suppresses
the radial cutoff error. Lemma~\ref{lem:carleman} then gives an upper
bound for the weighted \(L^2\) norm that contradicts the lower bound
from the height near \(r_0\).

\begin{proof}
Suppose, to the contrary, that for the constants to be chosen below,
\begin{equation}\label{eq:pinch}
 (1-\delta)\Lambda\le N(p_i,r)\le\Lambda
 \qquad(0\le i\le n-1,\ h\le r\le a_1h).
\end{equation}
To see why changing centers helps, first consider the case \(A=I\).
Fix \(x=p_0+r\theta\), where \(|\theta|=1\), and write \(w_i=p_i-p_0\).
Suppose that \(\theta\cdot w_i>bh\) for some \(i\ge1\) and a fixed
\(0<b<1\). Geometrically, the projection of the edge from \(p_0\) to
\(p_i\) onto the ray toward \(x\) has length greater than \(bh\).
Since \(|w_i|\le\sqrt n\,h\), for \(r\ge nh/b\) we have
\[
 r^2-|x-p_i|^2
 =r^2-|r\theta-w_i|^2
 =2r\,\theta\cdot w_i-|w_i|^2
 \ge 2rbh-nh^2\ge rbh.
\]
In particular \(|x-p_i|<r\). Dividing by \(r+|x-p_i|\le2r\) gives
\(r-|x-p_i|\ge bh/2\). Thus the same point \(x\) lies on
\(\partial B_r(p_0)\) and strictly inside \(B_{r-d}(p_i)\), with
\(d=bh/10\) and a margin of at least \(d\) for the interior estimate
\eqref{eq:interior}.

We can therefore estimate \(u(x)-u(p_i)\) using the height at the
smaller radius \(r-d\). Write \(K_i(s)=H(p_i,s)^{1/2}\). When \(A=I\),
the last integral in \eqref{eq:height-derivative} vanishes, so
\((\log K_i)'(s)=N(p_i,s)/s\). For \(h\le r-d<r\le a_1h\), the lower
bound in \eqref{eq:pinch} gives
\[
\begin{aligned}
 \frac{K_i(r-d)}{K_i(r)}
 &=\exp\left(-\int_{r-d}^r N(p_i,s)\,\frac{ds}{s}\right)\\
 &\le \left(1-\frac{d}{r}\right)^{(1-\delta)\Lambda}
 \le \exp\left(-(1-\delta)\Lambda\frac{d}{r}\right).
\end{aligned}
\]
Both heights here are taken at \(p_i\). Even if the relative decrease
\(d/r\) is small, it is bounded below by \(b/(10a_1)>0\) independently
of \(h\). Hence \(K_i(r-d)/K_i(r)\) is exponentially small in \(\Lambda\).


\smallskip\noindent\emph{1. Constructing the angular weight.}
For any choice of the first vertex, set
\begin{equation}\label{eq:simplex-chords}
 v_i=h^{-1}J_{p_0}^{-1}(p_i-p_0),\quad
 V=\operatorname{span}\{v_1,\ldots,v_{n-1}\},\quad
 \psi(\theta)=\sum_{i=1}^{n-1}v_i\cdot\theta+2\sigma_1|P_V\theta|^2,
\end{equation}
where \(P_V\) is the orthogonal projection onto \(V\). Let \(B_0\)
have columns \((p_i-p_0)/h\), so that \(B=J_{p_0}^{-1}B_0\) has
columns \(v_1,\ldots,v_{n-1}\). Denote its singular values by
\(s_1\ge\cdots\ge s_{n-1}\ge0\). By ellipticity,
\(\sqrt\lambda\,|z|\le |J_{p_0}^{-1}z|\le |z|/\sqrt\lambda\).
Thus \eqref{eq:simplex} gives \(|v_i|\le\sqrt{n/\lambda}\), and
Cauchy--Schwarz yields
\[
 s_1=\sup_{|x|=1}\left|\sum_{i=1}^{n-1}x_i v_i\right|
 \le\left(\sum_{i=1}^{n-1}|v_i|^2\right)^{1/2}
 \le\sqrt{n(n-1)/\lambda}=:C_B .
\]

Let \(\Delta=\operatorname{conv}\{p_0,\ldots,p_{n-1}\}\).
The parallelepiped spanned by the edges at \(p_0\) has \((n-1)!\)
times the volume of \(\Delta\). Dividing each edge by \(h\) multiplies
this volume by \(h^{1-n}\). Thus the Gram determinant formula gives
\[
 \sqrt{\det(B_0^{\mathsf T}B_0)}
 =\frac{(n-1)!}{h^{n-1}}\,\mathcal H^{n-1}(\Delta)
 \ge (n-1)!\sigma .
\]
In particular \(G_0=B_0^{\mathsf T}B_0\) is positive definite. Since
\(|Bx|^2\ge\lambda|B_0x|^2\), we have \(B^{\mathsf T}B\ge\lambda G_0\).
Thus \(G_0^{-1/2}B^{\mathsf T}B G_0^{-1/2}\ge\lambda I\).
Taking the product of its \(n-1\) eigenvalues gives
\(\det(B^{\mathsf T}B)\ge\lambda^{n-1}\det G_0\).
The eigenvalues of \(B^{\mathsf T}B\) are \(s_i^2\). Hence
\[
 C_B^{n-2}s_{n-1}\ge\prod_{i=1}^{n-1}s_i
 =\sqrt{\det(B^{\mathsf T}B)}
 \ge\lambda^{(n-1)/2}(n-1)!\sigma .
\]
The first inequality uses \(s_i\le C_B\) for \(1\le i\le n-2\).
Dividing by \(C_B^{n-2}\) gives a positive lower bound for \(s_{n-1}\)
depending only on \(n,\lambda,\sigma\). In particular \(\dim V=n-1\).

Fix \(\theta\in\mathbb S^{n-1}\) and write
\(\theta=z+z^\perp\), where \(z=P_V\theta\in V\) and \(z^\perp\in V^\perp\).
Each \(v_i\) belongs to \(V\), so \(v_i\cdot z^\perp=0\) and
\(v_i\cdot\theta=v_i\cdot z\). Since the rows of \(B^{\mathsf T}\)
are \(v_i^{\mathsf T}\), the entries of \(B^{\mathsf T}z\) are precisely
these \(n-1\) inner products. Bounding each squared entry by the largest
one gives
\[
 |B^{\mathsf T}z|^2
 =\sum_{i=1}^{n-1}|v_i\cdot\theta|^2
 \le (n-1)\max_{1\le i\le n-1}|v_i\cdot\theta|^2.
\]
For the reverse estimate in terms of \(|z|\), the restriction of
\(BB^{\mathsf T}\) to \(V=\operatorname{range}B\) has eigenvalues
\(s_1^2,\ldots,s_{n-1}^2\). Indeed, if \(B^{\mathsf T}B x=s_i^2 x\),
then \(BB^{\mathsf T}(Bx)=s_i^2 Bx\), and \(B\) maps an eigenbasis
of \(B^{\mathsf T}B\) onto a basis of \(V\). Thus
\[
 |B^{\mathsf T}z|^2=\langle BB^{\mathsf T}z,z\rangle
 \ge s_{n-1}^2|z|^2 \qquad (z\in V).
\]
Taking square roots and substituting \(z=P_V\theta\), we obtain
\[
 \max_i|v_i\cdot\theta|
 \ge \frac{|B^{\mathsf T}P_V\theta|}{\sqrt{n-1}}
 \ge \frac{s_{n-1}}{\sqrt{n-1}}|P_V\theta|
 \ge c|P_V\theta|.
\]
By the preceding bound on \(s_{n-1}\), we may take
\(c=\lambda^{(n-1)/2}(n-1)!\sigma/(\sqrt{n-1}\,C_B^{n-2})>0\),
uniformly in the choice of the first vertex. The projection is essential
here, since all the inner products vanish when \(\theta\in V^\perp\).

Take \(0<\sigma_1\le c/20\) and \(0<b<\min\{1,\sigma_1/[6(n-1)]\}\).
We claim that
\begin{equation}\label{eq:convex}
 \nabla_\theta^2\psi\ge \sigma_1 I
 \quad\text{on }\{\theta:\max_i v_i\cdot\theta\le 3b\}.
\end{equation}
Fix \(\theta\) in this patch. After rotating the coordinates, we may
assume that \(\theta=e_n\). We compute the entire Hessian matrix in
the local coordinates used in the proof of Lemma~\ref{lem:carleman}.
Write
\[
 \Theta(y)=(y,\rho(y)),\qquad \rho(y)=\sqrt{1-|y|^2},
 \qquad y\in\mathbb R^{n-1},\quad |y|<1 .
\]
Then \(\Theta(0)=\theta\). Since the spherical metric satisfies
\[
 g_{\alpha\beta}(0)=\delta_{\alpha\beta},\qquad
 \partial_\gamma g_{\alpha\beta}(0)=0,
\]
the matrix of \(\nabla_\theta^2\psi\) at \(\theta\) is the ordinary
Hessian \(D_y^2(\psi\circ\Theta)(0)\). In what follows, \(I\) is the
\((n-1)\times(n-1)\) identity matrix.

\smallskip\noindent\emph{The linear term.}
Set \(z_i=v_i\cdot\theta=(v_i)_n\). Since
\[
 v_i\cdot\Theta(y)=\sum_{\alpha=1}^{n-1}(v_i)_\alpha y_\alpha
                    +z_i\rho(y),
 \qquad D_y^2\rho(0)=-I,
\]
the linear part of \eqref{eq:simplex-chords} contributes
\[
 D_y^2\!\left(\sum_{i=1}^{n-1}v_i\cdot\Theta(y)\right)\!(0)
 =-\left(\sum_{i=1}^{n-1}z_i\right)I .
\]

\smallskip\noindent\emph{The quadratic term.}
Put \(s_\theta=|P_V\theta|\) and write \(P_V\) in block form relative
to \(\mathbb R^{n-1}\times\mathbb R\) as
\[
 P_V=\begin{pmatrix}Q&a\\ a^{\mathsf T}&s_\theta^2\end{pmatrix}.
\]
Here \(Q\) is symmetric, and the last diagonal entry is
\(e_n^{\mathsf T}P_Ve_n=|P_Ve_n|^2=s_\theta^2\), since
\(P_V^{\mathsf T}=P_V=P_V^2\). Thus
\[
\begin{aligned}
 |P_V\Theta(y)|^2
 &=\Theta(y)^{\mathsf T}P_V\Theta(y)\\
 &=y^{\mathsf T}Qy+2(a\cdot y)\rho(y)+s_\theta^2(1-|y|^2).
\end{aligned}
\]
The middle term is odd in \(y\), so its second derivatives vanish at
the origin. Differentiating the other two terms gives
\[
 D_y^2\bigl(|P_V\Theta(y)|^2\bigr)\big|_{y=0}
 =2Q-2s_\theta^2 I .
\]

To estimate \(Q\) from below, observe that \(0\le P_V\le I_n\)
implies \(0\le Q\le I\) by restriction to the first \(n-1\) coordinates.
The projection \(P_V\) has rank \(n-1\), so
\[
 \operatorname{tr}Q+s_\theta^2=\operatorname{tr}P_V=n-1,\qquad
 \operatorname{tr}(I-Q)=s_\theta^2 .
\]
All eigenvalues of \(I-Q\) are nonnegative. Each is therefore at most
their sum \(s_\theta^2\), which gives \(Q\ge(1-s_\theta^2)I\).
The contribution of the quadratic part of \(\psi\) therefore satisfies
\[
 4\sigma_1(Q-s_\theta^2 I)\ge4\sigma_1(1-2s_\theta^2)I .
\]

\smallskip\noindent\emph{Combining the two terms.}
The projection estimate above gives \(\max_i|z_i|\ge c s_\theta\),
while the patch condition gives \(z_i\le3b\). Writing
\((z_i)_+=\max\{z_i,0\}\), we find
\[
\begin{aligned}
 -\sum_{i=1}^{n-1}z_i
 &=\sum_{i=1}^{n-1}|z_i|-2\sum_{i=1}^{n-1}(z_i)_+\\
 &\ge\max_i|z_i|-6(n-1)b
 \ge c s_\theta-6(n-1)b .
\end{aligned}
\]
Since \(0\le s_\theta\le1\), we have \(s_\theta^2\le s_\theta\). Hence
\[
\begin{aligned}
 \nabla_\theta^2\psi
 &=-\left(\sum_{i=1}^{n-1}z_i\right)I+4\sigma_1(Q-s_\theta^2 I)\\
 &\ge \bigl[c s_\theta-6(n-1)b+4\sigma_1(1-2s_\theta^2)\bigr]I\\
 &\ge \bigl[4\sigma_1+(c-8\sigma_1)s_\theta-6(n-1)b\bigr]I\\
 &\ge 3\sigma_1 I .
\end{aligned}
\]
The last inequality follows from \(\sigma_1\le c/20\) and
\(6(n-1)b<\sigma_1\). This proves \eqref{eq:convex} throughout the patch.

Set
\begin{equation}\label{eq:angular-cutoff}
 G=\{\theta:\max_i v_i\cdot\theta>b\},\qquad
 \chi(\theta)=\prod_{i=1}^{n-1}\chi_0(v_i\cdot\theta/b),
\end{equation}
where \(0\le\chi_0\le1\) is smooth, equals one on \((-\infty,5/4]\),
and vanishes on \([2,\infty)\). To see where \(\chi\) can vary, put
\(m(\theta)=\max_i v_i\cdot\theta\). The product in
\eqref{eq:angular-cutoff} is smooth even where several indices attain
the maximum, since each factor is smooth. If \(m(\theta)\le 5b/4\),
then every factor equals one. In particular, \(\chi=1\) off \(G\),
where \(m(\theta)\le b\). If \(m(\theta)\ge 2b\), at least one factor
vanishes, so the entire product is zero.

Thus \(\chi\) is constant on each of the open sets
\(\{m<5b/4\}\) and \(\{m>2b\}\). For every \(k\ge1\) we therefore have
\[
 \operatorname{supp}(\nabla_\theta^k\chi)
 \subset \{\theta:5b/4\le m(\theta)\le 2b\}\subset G .
\]
The strict inequality \(5b/4>b\) ensures that even the boundary of
this region lies in \(G\), where \eqref{eq:cone-height} will control
the errors from differentiating \(\chi\). On the other hand,
\[
 \operatorname{supp}\chi\subset\{\theta:m(\theta)\le 2b\}
 \subset\omega:=\{\theta:m(\theta)<3b\}.
\]
Since \(m\) is continuous, the middle set is closed in the compact
sphere. Hence \(\chi\) has compact support in the open patch \(\omega\),
where the Hessian bound \eqref{eq:convex} holds.

\smallskip\noindent\emph{2. Changing centers on the annulus.}
Take \(R\) sufficiently large in terms of \(b\) and the uniform bound for
the edge lengths \(|v_i|\). For \(W>2\), set
\begin{equation}\label{eq:annulus}
 r_1=Rh,\qquad r_0=e^W r_1,\qquad r_m=e^W r_0,\qquad
 2r_m=a_1h,\qquad t=\log(r/r_0).
\end{equation}
In particular \(a_1=2Re^{2W}\), and \(r_1\le r\le r_m\) corresponds to
\(-W\le t\le W\). We will choose \(W\) below and take \(h_0\) small enough
that \eqref{eq:height-growth} holds for all admissible radii
up to \(a_1h_0\).
Relabel the vertices so that
\begin{equation}\label{eq:height-max}
 H_* = H(p_0,r_0)^{1/2}
     = \max_{0\le i\le n-1}H(p_i,r_0)^{1/2}.
\end{equation}

Use \eqref{eq:simplex-chords} and \eqref{eq:angular-cutoff} with this ordering.
All vertex heights can now be compared to the single value \(H_*>0\).

For \(r_1\le r\le r_m\) and \(\theta\in G\), take \(i\) with
\(v_i\cdot\theta>b\) and put \(x=p_0+J_{p_0}r\theta\), \(d=bh/10\).
By \eqref{eq:coordinates}, the coordinates \(y_i\) of \(x\) centered at
\(p_i\) satisfy \(x=p_i+J_{p_i}y_i\). Since \eqref{eq:simplex-chords}
gives \(p_i-p_0=hJ_{p_0}v_i\), we obtain
\[
\begin{aligned}
 y_i&=J_{p_i}^{-1}\bigl((x-p_0)-(p_i-p_0)\bigr)\\
    &=J_{p_i}^{-1}J_{p_0}(r\theta-hv_i).
\end{aligned}
\]
Thus \(r\theta-hv_i\) accounts for the translation of the center, and
\(T=J_{p_i}^{-1}J_{p_0}\) accounts for the change of coordinates.

To bound the change in length caused by \(T\), use
\(|A(p_0)-A(p_i)|\le L|p_0-p_i|\le\sqrt n\,Lh\) from
\eqref{eq:equation} and \eqref{eq:simplex}. For every \(z\in\mathbb R^n\),
\[
\begin{aligned}
 \langle A(p_0)z,z\rangle
 &\le \langle A(p_i)z,z\rangle+\sqrt n\,Lh\,|z|^2\\
 &\le \left(1+\frac{\sqrt n}{\lambda}Lh\right)
       \langle A(p_i)z,z\rangle,
\end{aligned}
\]
where the last step uses \(\lambda|z|^2\le\langle A(p_i)z,z\rangle\).
This is the quadratic form inequality \(A(p_0)\le(1+CLh)A(p_i)\)
with \(C=\sqrt n/\lambda\). Since the matrices \(J_p\) are symmetric
and \(J_p^2=A(p)\), multiplying on the left and right by
\(J_{p_i}^{-1}\) gives
\[
 TT^{\mathsf T}=J_{p_i}^{-1}A(p_0)J_{p_i}^{-1}
 \le (1+CLh)J_{p_i}^{-1}A(p_i)J_{p_i}^{-1}
 =(1+CLh)I .
\]
The largest eigenvalue of \(TT^{\mathsf T}\) is \(\|T\|^2\), so
\(\|J_{p_i}^{-1}J_{p_0}\|\le\sqrt{1+CLh}\le1+CLh\).

We first estimate the decrease in radius due to translation.
Since \(|\theta|=1\), \(v_i\cdot\theta>b\), and
\(|v_i|^2\le n/\lambda\) by Step~1, we have
\[
\begin{aligned}
 |r\theta-hv_i|^2
 &=r^2-2rh\,v_i\cdot\theta+h^2|v_i|^2\\
 &\le r^2-2rbh+\frac{n}{\lambda}h^2 .
\end{aligned}
\]
Choose \(R\ge 2n/(\lambda b)\). Since \(r\ge Rh\), the last term
satisfies \((n/\lambda)h^2\le rbh/2\). It follows that
\[
 |r\theta-hv_i|^2
 \le r^2-\tfrac32 rbh
 \le r^2-rbh+\tfrac14 b^2h^2
 =\left(r-\tfrac12 bh\right)^2 .
\]
Since \(r>bh/2\), taking square roots gives
\(|r\theta-hv_i|\le r-bh/2=r-5d\).

We next bound how much of this decrease can be lost in the change of
coordinates. Once \(a_1\) is fixed, choose \(h_0\) small enough that
\(CL a_1h_0/2\le b/10\). By \eqref{eq:annulus},
\(r\le r_m=a_1h/2\le a_1h_0/2\), so
\[
 CLh\,|r\theta-hv_i|\le CLhr\le bh/10=d.
\]
Thus the translation saves at least \(5d\) in radius and the change
of coordinates costs at most \(d\). Using the bound on \(\|T\|\), we get
\begin{equation}\label{eq:radiusgain}
\begin{aligned}
 |J_{p_i}^{-1}(x-p_i)|
 &=|T(r\theta-hv_i)|\\
 &\le (1+CLh)|r\theta-hv_i|\\
 &\le (r-5d)+d=r-4d\le r-2d .
\end{aligned}
\end{equation}
The last bound leaves a margin of at least \(d\) inside the ellipsoid
of radius \(r-d\) centered at \(p_i\), as needed for \eqref{eq:interior}.

We compare the heights first at \(r\) and \(r_0\), then at \(r-d\)
and \(r\), keeping the center \(p_i\) fixed in each comparison.
Write \(K_i(s)=H(p_i,s)^{1/2}>0\). Since
\(\log K_i(s)=\tfrac12\log H(p_i,s)\), taking logarithms in
\eqref{eq:height-growth} and dividing by two gives
\[
 \left|\log\frac{K_i(\rho)}{K_i(s)}
       -\int_s^\rho N(p_i,\tau)\,\frac{d\tau}{\tau}\right|
 \le C_H|\rho-s|,\qquad h\le s,\rho\le a_1h .
\]
This holds in either order of the radii, since interchanging them
changes the sign of both terms inside the absolute value.

First take \(s=r_0\) and \(\rho=r\). For \(r_0\le r\le a_1h\),
the upper bound in \eqref{eq:pinch} gives
\[
 \int_{r_0}^{r}N(p_i,s)\,\frac{ds}{s}
 \le\Lambda\int_{r_0}^{r}\frac{ds}{s}
 =\Lambda\log\frac{r}{r_0}=\Lambda t.
\]
For \(h\le r<r_0\), reversing the limits introduces a minus sign.
Thus the lower bound \(N(p_i,s)\ge(1-\delta)\Lambda\) in
\eqref{eq:pinch} yields
\[
\begin{aligned}
 \int_{r_0}^{r}N(p_i,s)\,\frac{ds}{s}
 &=-\int_r^{r_0}N(p_i,s)\,\frac{ds}{s}\\
 &\le -(1-\delta)\Lambda\int_r^{r_0}\frac{ds}{s}\\
 &=-(1-\delta)\Lambda\log\frac{r_0}{r}
  =(1-\delta)\Lambda t.
\end{aligned}
\]
Since \(t=\log(r/r_0)<0\), we have \(-t=|t|\), and hence
\[
 (1-\delta)\Lambda t=\Lambda t-\delta\Lambda t
 =\Lambda t+\delta\Lambda|t|.
\]
In both cases the integral is at most
\(\Lambda t+\delta\Lambda|t|\). Exponentiating the upper bound for
the logarithmic ratio and using \(K_i(r_0)\le H_*\) from
\eqref{eq:height-max}, we obtain
\[
\begin{aligned}
 K_i(r)
 &\le K_i(r_0)\exp\bigl(\Lambda t+\delta\Lambda|t|+C_H|r-r_0|\bigr)\\
 &\le e^{C_H a_1h_0}H_*e^{\Lambda t+\delta\Lambda|t|},
\end{aligned}
\]
where we used \(|r-r_0|\le a_1h\le a_1h_0\).

For the second comparison let \(r_1\le r\le r_m\). Since \(d=bh/10\)
and \(r_1=Rh\), we have \(r-d\ge(R-b/10)h\ge h\) by the choice of \(R\).
Also \(r\le r_m=a_1h/2\), so \eqref{eq:pinch} holds throughout
\([r-d,r]\). Taking \(s=r\) and \(\rho=r-d\) in the height comparison
above and reversing the limits gives
\[
\begin{aligned}
 \log\frac{K_i(r-d)}{K_i(r)}
 &\le -\int_{r-d}^{r}N(p_i,s)\,\frac{ds}{s}+C_Hd\\
 &\le -(1-\delta)\Lambda\int_{r-d}^{r}\frac{ds}{s}+C_Hd\\
 &\le -(1-\delta)\Lambda\,\frac{d}{r}+C_Hd .
\end{aligned}
\]
Indeed, \(1/s\ge1/r\) on this interval of length \(d\), so
\(\log(r/(r-d))=\int_{r-d}^r ds/s\ge d/r\). The negative coefficient
in front of the integral reverses the inequality. Exponentiating yields
\[
 K_i(r-d)\le e^{C_Hd}e^{-(1-\delta)\Lambda d/r}K_i(r).
\]
Both error factors are bounded by \(C=e^{C_H a_1h_0}\), independently
of \(i,h,r\) and \(\Lambda\). Returning to \(H\), we conclude that
\begin{equation}\label{eq:heightratio}
\begin{aligned}
 H(p_i,r)^{1/2}&\le C H_* e^{\Lambda t+\delta\Lambda|t|}
 &&(h\le r\le a_1h),\\
 H(p_i,r-d)^{1/2}&\le C e^{-(1-\delta)\Lambda d/r}H(p_i,r)^{1/2}
 &&(r_1\le r\le r_m).
\end{aligned}
\end{equation}
Changing centers also changes the constant subtracted from \(u\).
In the coordinates centered at \(p_0\), the vertex \(p_i\) corresponds
to \(hv_i=J_{p_0}^{-1}(p_i-p_0)\). Thus \eqref{eq:coordinates} gives
\(u_{p_0}(hv_i)=u(p_i)-u(p_0)\). Require also \(R>4\sqrt{n/\lambda}\)
in the initial choice of \(R\). By the bound on \(|v_i|\) in Step~1,
\[
 |hv_i|\le h\sqrt{n/\lambda}<Rh/4=r_1/4 .
\]
Apply \eqref{eq:interior} at \(p_0\) with radius \(r_1/2\) and margin
\(r_1/4\). The inner radius is \(r_1/2-r_1/4=r_1/4\), so the estimate
applies at \(hv_i\) and gives
\[
 |u(p_i)-u(p_0)|
 \le \sup_{B_{r_1/4}}|u_{p_0}|
 \le C\left(\frac{r_1/2}{r_1/4}\right)^{n/2}H(p_0,r_1/2)^{1/2}.
\]
The ratio in parentheses is \(2\), so we absorb \(2^{n/2}\) into \(C\).

Although \(r_1/2\) lies below the inner radius of the annulus, it
satisfies \(h\le r_1/2<a_1h\). Hence the first inequality in
\eqref{eq:heightratio} applies with center \(p_0\) and \(r=r_1/2\).
Since \(r_0=e^W r_1\), at this radius we have
\[
 t=\log\frac{r_1/2}{e^W r_1}=-(W+\log 2)<0,\qquad
 |t|=W+\log 2.
\]
It follows that
\[
 \Lambda t+\delta\Lambda|t|
 =-\Lambda(W+\log 2)+\delta\Lambda(W+\log 2)
 =-(1-\delta)\Lambda(W+\log 2).
\]
Combining the two estimates gives
\begin{equation}\label{eq:vertex-values}
 |u(p_i)-u(p_0)|\le C H(p_0,r_1/2)^{1/2}
     \le C H_* e^{-(1-\delta)\Lambda(W+\log 2)} .
\end{equation}

\smallskip\noindent\emph{3. Estimates on the cylinder.}
At \(p_0\) the normalized equation is
\(\diver_y(A_{p_0}\nabla_y u_{p_0})=0\). Since \(A_{p_0}(0)=I\) and
\(A_{p_0}\) is Lipschitz with constant at most \(CL\), we have
\[
 |A_{p_0}(y)-I|+r|\nabla_y A_{p_0}(y)|\le CLr_m
 \qquad(r_1<r=|y|<r_m)
\]
almost everywhere. Put \(U(t,\theta)=u_{p_0}(r\theta)\), \(r=r_0e^t\).
On the cylinder we use the product metric
\(dt^2+g_{\mathbb S^{n-1}}\) and the volume element \(dt\,d\theta\).
Let \(a\) denote the matrix of \(A_{p_0}(r\theta)\) in the radial and
tangential directions. The polar coordinate calculation in
Section~\ref{sec:carleman} gives its block form and the corresponding
coefficient bound. Applying \eqref{eq:carleman-pullback} with
\(b_E=c_E=0\) gives
\begin{equation}\label{eq:cyl}
 \mathcal L U=0,\qquad
 \mathcal L=\diver(a\nabla)+(n-2)\langle a\,\partial_t,\nabla\rangle,
 \qquad \|a-I\|_{W^{1,\infty}}\le C Lr_m .
\end{equation}

For \(\theta\in G\), \eqref{eq:radiusgain} places \(x\) inside the
ellipsoid of radius \(r-d\) at \(p_i\) with a further margin of at least \(d\).
Use \eqref{eq:interior} there and write
\(u(x)-u(p_0)=(u(x)-u(p_i))+(u(p_i)-u(p_0))\).
The polar gradient formula gives
\[
 |\nabla U|^2=|\partial_t U|^2+|\nabla_\theta U|^2
 =r^2|\nabla_y u_{p_0}(r\theta)|^2 .
\]
By ellipticity, changing the normalized coordinates from \(p_i\) to
\(p_0\) changes the gradient norm by at most a fixed factor. Thus the
gradient part of \eqref{eq:interior} contributes an additional factor
of \(Cr/d\) on the cylinder. Hence
\[
 |U|+|\nabla U|
 \le C(r/d)^{1+n/2}H(p_i,r-d)^{1/2}+|u(p_i)-u(p_0)|.
\]
Set \(\beta=\min\{b/(20a_1),(\log 2)/8\}\) and require \(\delta\le1/2\).
We estimate the two terms separately. Since \(d=bh/10\) and
\(r\le r_m=a_1h/2\) by \eqref{eq:annulus}, we have
\[
 \frac{d}{r}\ge\frac{bh/10}{a_1h/2}=\frac{b}{5a_1},
 \qquad
 (1-\delta)\frac{d}{r}\ge\frac{b}{10a_1}\ge2\beta .
\]
In particular, \((r/d)^{1+n/2}\le(5a_1/b)^{1+n/2}\), a constant
independent of \(h\) and \(\Lambda\). Applying first the second and
then the first inequality in \eqref{eq:heightratio} gives
\[
\begin{aligned}
 (r/d)^{1+n/2}H(p_i,r-d)^{1/2}
 &\le C e^{-(1-\delta)\Lambda d/r}H(p_i,r)^{1/2}\\
 &\le C e^{-2\beta\Lambda}H_*e^{\Lambda t+\delta\Lambda|t|}.
\end{aligned}
\]

For the vertex difference, the minimum of \(t+\delta|t|\) on
\([-W,W]\) occurs at \(t=-W\). Indeed,
\[
 t+\delta|t|=(1-\delta)t+\delta(t+|t|)
 \ge (1-\delta)t\ge -(1-\delta)W .
\]
Also \((1-\delta)\log 2\ge(\log 2)/2\ge4\beta\).
Separating the two factors in \eqref{eq:vertex-values}, we obtain
\[
\begin{aligned}
 |u(p_i)-u(p_0)|
 &\le C H_* e^{-(1-\delta)\Lambda W}
              e^{-(1-\delta)\Lambda\log 2}\\
 &\le C H_* e^{\Lambda t+\delta\Lambda|t|}e^{-4\beta\Lambda}.
\end{aligned}
\]
Since \(e^{-4\beta\Lambda}\le e^{-2\beta\Lambda}\), adding the two
estimates yields
\begin{equation}\label{eq:cone-height}
 |U|+|\nabla U|\le C H_* e^{\Lambda t+\delta\Lambda|t|-2\beta\Lambda}
 \qquad (|t|\le W,\ \theta\in G).
\end{equation}

For arbitrary \(\theta\in\mathbb S^{n-1}\), we keep the center \(p_0\)
and enlarge the radius to \(\rho=r(1+\Lambda^{-1})\). Since
\(\Lambda\ge1\), we have \(h\le r<\rho\le2r_m=a_1h\). Thus
\eqref{eq:pinch} applies on \([r,\rho]\), and \eqref{eq:height-growth} gives
\[
\begin{aligned}
 \log\frac{K_0(\rho)}{K_0(r)}
 &\le \int_r^\rho N(p_0,s)\,\frac{ds}{s}+C_H(\rho-r)\\
 &\le \Lambda\log(1+\Lambda^{-1})+C_H(\rho-r)
 \le 1+C_Ha_1h_0 .
\end{aligned}
\]
Here we used \(\log(1+x)\le x\) for \(x\ge0\). Hence
\(K_0(\rho)\le C K_0(r)\) uniformly in \(h\) and \(\Lambda\).

Choose the margin \(d_\Lambda=(\rho-r)/2=r/(2\Lambda)\). Then
\(r<\rho-d_\Lambda\), so \(r\theta\in B_{\rho-d_\Lambda}\), and
\(\rho/d_\Lambda=2(\Lambda+1)\le4\Lambda\).
Since \(|\nabla U|=r|\nabla_y u_{p_0}(r\theta)|\), applying
\eqref{eq:interior} at \(p_0\) with radius \(\rho\) gives
\[
\begin{aligned}
 |U|+\frac{1}{2\Lambda}|\nabla U|
 &= |u_{p_0}(r\theta)|+d_\Lambda|\nabla_y u_{p_0}(r\theta)|\\
 &\le C(\rho/d_\Lambda)^{n/2}K_0(\rho)
 \le C\Lambda^{n/2}K_0(r).
\end{aligned}
\]
Multiplying by \(2\Lambda\ge1\) and applying the first inequality in
\eqref{eq:heightratio} at \(p_0\) and radius \(r\), we obtain
\begin{equation}\label{eq:full-height}
 |U|+|\nabla U|\le C\Lambda^{1+n/2}H_*e^{\Lambda t+\delta\Lambda|t|}
 \qquad (|t|\le W).
\end{equation}

\smallskip\noindent\emph{4. The cutoff errors and the contradiction.}
By \eqref{eq:simplex-chords}, \(\psi\) is a linear combination of the
coordinate functions \(\theta_j\) and their products \(\theta_j\theta_k\)
on the sphere, since \(|P_V\theta|^2=\theta\cdot P_V\theta\).
These functions have \(C^3\) norms bounded in terms of \(n\). Using
\(\|P_V\|\le1\) and \(|v_i|\le\sqrt{n/\lambda}\), we obtain
\[
 \|\psi\|_{C^3(\mathbb S^{n-1})}
 \le C_n\Bigl(\sum_{i=1}^{n-1}|v_i|+\sigma_1\Bigr)
 \le C_n\bigl((n-1)\sqrt{n/\lambda}+\sigma_1\bigr).
\]
Thus we can fix a common bound \(M\ge1\) for every choice of the first
vertex. With this \(M\), let \(\kappa_0,c_0\) be the constants in
Lemma~\ref{lem:carleman}. We choose the parameters so that
\begin{equation}\label{eq:flat-parameters}
\begin{gathered}
 0<\epsilon/\kappa\le c_0\sigma_1/2,\qquad
 W>2,\qquad (\epsilon/\kappa)W^2/4\ge 8M,\\
 0<\kappa\le\kappa_0,\qquad 2\epsilon W\le1/4,\qquad
 \kappa M\le\beta/8,\\
 0<\delta\le1/2,\qquad\delta(W+1)\le\kappa M,\qquad
 CLr_m\le c_0\kappa\sigma_1/2.
\end{gathered}
\end{equation}
The radial cutoff will vary only where \(|t|\ge W/2\). There we want
\(\epsilon t^2\ge8\kappa M\), while \eqref{eq:carleman-data} requires
\(2\epsilon W\le1/4\) on the whole annulus. To satisfy both conditions,
first fix the ratio \(\alpha=\epsilon/\kappa\) and the width \(W\) by
\[
 \alpha=\frac{c_0\sigma_1}{2},\qquad
 W=\max\left\{3,\sqrt{\frac{32M}{\alpha}}\right\}.
\]
Then \(\epsilon W^2/4=\kappa\alpha W^2/4\ge8\kappa M\) for every
\(\kappa>0\) with \(\epsilon=\alpha\kappa\). By \eqref{eq:annulus},
this choice of \(W\) fixes \(a_1=2Re^{2W}\) and hence
\(\beta=\min\{b/(20a_1),(\log 2)/8\}>0\).

We can now take
\[
 \kappa=\min\left\{\kappa_0,\frac{1}{8\alpha W},
                    \frac{\beta}{8M}\right\},\qquad
 \epsilon=\alpha\kappa,\qquad
 \delta=\min\left\{\frac12,\frac{\kappa M}{W+1}\right\}.
\]
Indeed, the last two bounds on \(\kappa\) give
\(2\epsilon W=2\alpha\kappa W\le1/4\) and \(\kappa M\le\beta/8\),
respectively. The choice of \(\delta\) gives \(\delta(W+1)\le\kappa M\).

Finally, choose \(h_0>0\) small enough to meet the earlier radius
conditions and to ensure \(CL a_1h_0\le c_0\kappa\sigma_1\).
Since \(r_m=a_1h/2\le a_1h_0/2\), the coefficient bound
\(\eta=CLr_m\) from Step~3 satisfies
\[
 \epsilon+\eta
 \le \alpha\kappa+\frac{CL a_1h_0}{2}
 \le \frac{c_0\kappa\sigma_1}{2}+\frac{c_0\kappa\sigma_1}{2}
 =c_0\kappa\sigma_1 .
\]
Thus all conditions in \eqref{eq:flat-parameters} hold uniformly for
\(0<h\le h_0\), independently of \(\Lambda\).

Fix \(\zeta_0\in C_c^\infty((-1,1))\) with \(0\le\zeta_0\le1\) and
\(\zeta_0=1\) on \([-1/2,1/2]\). Set \(\zeta(t)=\zeta_0(t/W)\). Then \(\zeta=1\)
on \([-W/2,W/2]\) and \(\zeta\) vanishes near both endpoints of
\((-W,W)\). On the sector
\(\mathcal A=\{y:r_1<|y|<r_m,\ y/|y|\in\omega\}\), set
\[
 v(y)=\zeta(\log(|y|/r_0))\,\chi(y/|y|)\,u_{p_0}(y).
\]
By \eqref{eq:annulus}, the change of variables \(y=r_0e^t\theta\)
maps \(\mathcal C=(-W,W)\times\omega\) onto \(\mathcal A\).
In these coordinates,
\[
 f(t,\theta)=v(r_0e^t\theta)=\zeta(t)\chi(\theta)U(t,\theta),
 \qquad
 \operatorname{supp} f\subset
 \operatorname{supp}\zeta\times\operatorname{supp}\chi .
\]
The product on the right is compact in \(\mathcal C\) by the choice of
\(\zeta\) and Step~1. Its image is compact in \(\mathcal A\), so \(v\)
vanishes near the boundary of the sector. Interior regularity for the
equation with Lipschitz coefficients gives
\(u_{p_0}\in W^{2,2}_{\mathrm{loc}}(\mathcal A)\). Multiplication by
the smooth, compactly supported cutoff therefore gives
\(v\in W^{2,2}(\mathcal A)\).

By \eqref{eq:convex} and \eqref{eq:flat-parameters}, we may now apply
Lemma~\ref{lem:carleman} with \(Pv=\diver_y(A_{p_0}\nabla_y v)\) and
\(\tau=\Lambda\ge\max\{1,\tau_0\}\). Write
\(\varphi(t,\theta)=\Phi(r\theta)=-t-\epsilon t^2+\kappa\psi(\theta)\),
where \(r=r_0e^t\). Since \(\mathcal L f=r^2(Pv)(r\theta)\) by
\eqref{eq:carleman-pullback} and \(dy=r^n\,dt\,d\theta\), the integral
on the right of \eqref{eq:carleman-euclidean} becomes
\[
 \int_{\mathcal A}r^{4-n}e^{2\Lambda\Phi}|Pv|^2\,dy
 =\int_{\mathcal C}e^{2\Lambda\varphi}|\mathcal L f|^2\,dt\,d\theta
 =\|e^{\Lambda\varphi}\mathcal L f\|_2^2 .
\]
We estimate this term in \eqref{eq:carleman-cylinder} by locating the
derivatives of the cutoffs.

Put \(\xi=\zeta\chi\). Expanding
\(a\nabla(\xi U)=\xi a\nabla U+U a\nabla\xi\) gives
\[
\begin{aligned}
 \diver(a\nabla(\xi U))
 &=\xi\diver(a\nabla U)+U\diver(a\nabla\xi)\\
 &\quad+\langle\nabla\xi,a\nabla U\rangle
       +\langle\nabla U,a\nabla\xi\rangle .
\end{aligned}
\]
The last two terms agree by symmetry of \(a\). The first-order term in
\eqref{eq:cyl} obeys the ordinary product rule, so
\(\mathcal L(\xi U)=\xi\mathcal L U+U\mathcal L\xi
+2\langle a\nabla\xi,\nabla U\rangle\). Since \(\mathcal L U=0\),
\begin{equation}\label{eq:annular-commutator}
 \mathcal L f=2\langle a\nabla(\zeta\chi),\nabla U\rangle
                 +U\mathcal L(\zeta\chi).
\end{equation}
Applying the same rules to \(\xi\) yields
\[
\begin{aligned}
 \nabla\xi&=\chi\zeta'\partial_t+\zeta\nabla_\theta\chi,\\
 \mathcal L\xi&=\chi\mathcal L\zeta+\zeta\mathcal L\chi
       +2\zeta'\langle a\partial_t,\nabla_\theta\chi\rangle .
\end{aligned}
\]
The mixed term can be nonzero because \(a\partial_t\) may have an
angular component. It vanishes wherever either cutoff is locally constant.

By \eqref{eq:angular-cutoff}, derivatives of \(\chi\) are supported in
\(G\), and derivatives of \(\zeta\) are supported where \(|t|\ge W/2\).
Thus \(\mathcal L f\) vanishes outside the union of the two regions
\[
 \mathcal C_\theta=\{(t,\theta)\in\mathcal C:\theta\in G\},\qquad
 \mathcal C_t=\{(t,\theta)\in\mathcal C:|t|\ge W/2\}.
\]
By \eqref{eq:cyl}, \(a\) and its first derivatives are bounded.
The derivatives of the cutoffs through order two are uniformly bounded,
since \(W,b\) are fixed and \(|v_i|\le\sqrt{n/\lambda}\). Hence
\(|\nabla\xi|+|\mathcal L\xi|\le C\) almost everywhere, and
\eqref{eq:annular-commutator} gives
\[
 |\mathcal L f|\le C(|U|+|\nabla U|).
\]

Both \eqref{eq:cone-height} and \eqref{eq:full-height} contain the same
growth factor. Multiplying it by the weight cancels the linear term in
\(t\) and gives
\[
 e^{\Lambda\varphi}e^{\Lambda t+\delta\Lambda|t|}
 =e^{(-\epsilon t^2+\delta|t|+\kappa\psi)\Lambda}
 \le e^{(-\epsilon t^2+\delta W+\kappa M)\Lambda}.
\]
On \(\mathcal C_\theta\), we use the gain in \eqref{eq:cone-height}
and bound \(e^{-\epsilon t^2\Lambda}\) by one. This gives
\[
 e^{\Lambda\varphi}|\mathcal L f|
 \le C H_* e^{(-2\beta+\delta W+\kappa M)\Lambda}.
\]
On \(\mathcal C_t\), the inequality \(t^2\ge W^2/4\) supplies decay
for every direction. Using \eqref{eq:full-height}, we obtain
\[
 e^{\Lambda\varphi}|\mathcal L f|
 \le C\Lambda^{1+n/2}H_*
      e^{(-\epsilon W^2/4+\delta W+\kappa M)\Lambda}.
\]

Each region has \(dt\,d\theta\) volume at most
\(2W|\mathbb S^{n-1}|\), independently of \(h\) and \(\Lambda\).
For \(F=e^{\Lambda\varphi}\mathcal L f\), we therefore have
\[
 \|F\|_2
 \le \|F\|_{L^2(\mathcal C_\theta)}+\|F\|_{L^2(\mathcal C_t)}
 \le C\bigl(\|F\|_{L^\infty(\mathcal C_\theta)}
           +\|F\|_{L^\infty(\mathcal C_t)}\bigr).
\]
The first inequality holds even when the two regions overlap, since
\(F=0\) outside their union. Substituting the two pointwise estimates
and using \(\Lambda^{1+n/2}\ge1\), we obtain
\begin{equation}\label{eq:cutoff-error}
\begin{aligned}
 \|e^{\Lambda\varphi}\mathcal L f\|_2
 &\le C\Lambda^{1+n/2}H_*
 \left(e^{(-2\beta+\delta W+\kappa M)\Lambda}
      +e^{(-\epsilon W^2/4+\delta W+\kappa M)\Lambda}\right)\\
 &\le C\Lambda^{1+n/2}H_*e^{-3\kappa M\Lambda}.
\end{aligned}
\end{equation}
For the last inequality, \eqref{eq:flat-parameters} gives
\(\delta W\le\kappa M\), \(2\beta\ge16\kappa M\), and
\(\epsilon W^2/4\ge8\kappa M\). Thus
\[
\begin{aligned}
 -2\beta+\delta W+\kappa M
 &\le (-16+1+1)\kappa M=-14\kappa M,\\
 -\epsilon W^2/4+\delta W+\kappa M
 &\le (-8+1+1)\kappa M=-6\kappa M.
\end{aligned}
\]
Both exponentials are therefore bounded by \(e^{-3\kappa M\Lambda}\).
This weaker common bound suffices for the comparison with
\eqref{eq:cutoff-lower} below.

We next show that the cutoffs retain a fixed fraction of the spherical
\(L^2\) mass near \(t=0\). Consider the interval
\[
 I_\Lambda=[-1/\Lambda,1/\Lambda].
\]
Its length is chosen so that the frequency bound allows the height to
change by at most a fixed factor. Indeed, since \(\Lambda\ge1\) and
\(W>2\), we have \(I_\Lambda\subset[-W/2,W/2]\). Thus \(\zeta=1\)
there and \(r=r_0e^t\) belongs to \([r_1,r_m]\) by \eqref{eq:annulus}.
For \(t\in I_\Lambda\), the bound \(0\le N(p_0,s)\le\Lambda\) in
\eqref{eq:pinch} gives, in either order of the radii,
\[
 \left|\int_{r_0}^{r}N(p_0,s)\,\frac{ds}{s}\right|
 \le \Lambda\left|\log\frac{r}{r_0}\right|
 =\Lambda|t|\le1 .
\]
Since \(K_0(r_0)=H_*\) by \eqref{eq:height-max}, the logarithmic form
of \eqref{eq:height-growth} in Step~2 yields
\[
 \log\frac{K_0(r)}{H_*}
 \ge \int_{r_0}^{r}N(p_0,s)\,\frac{ds}{s}-C_H|r-r_0|
 \ge -1-C_Ha_1h_0 .
\]
In particular, \(K_0(r)\ge e^{-1-C_Ha_1h_0}H_*\) throughout this interval.

To pass to the spherical norm, substitute \(y=r\theta\) in
\eqref{eq:frequency}. The surface element \(dS(y)=r^{n-1}d\theta\)
cancels the factor \(r^{1-n}\), so
\[
\begin{aligned}
 K_0(r)^2
 &=r^{1-n}\int_{\partial B_r}\mu_{p_0}(y)|u_{p_0}(y)|^2\,dS(y)\\
 &=\int_{\mathbb S^{n-1}}\mu_{p_0}(r\theta)|U(t,\theta)|^2\,d\theta .
\end{aligned}
\]
By \eqref{eq:coordinates} and ellipticity,
\[
 \mu_{p_0}(r\theta)=\langle A_{p_0}(r\theta)\theta,\theta\rangle
 \le \lambda^{-1}|J_{p_0}^{-1}\theta|^2\le\lambda^{-2}.
\]
Consequently,
\[
 \|U(t,\cdot)\|_{L^2(\mathbb S^{n-1})}
 \ge\lambda K_0(r)\ge c_1 H_*,
 \qquad c_1=\lambda e^{-1-C_Ha_1h_0}>0 .
\]

We now estimate how much of this mass can lie in \(G\).
For \(t\in I_\Lambda\), we have
\(\Lambda t+\delta\Lambda|t|\le 1+\delta\). Hence \eqref{eq:cone-height}
and \(|G|\le|\mathbb S^{n-1}|\) give
\[
 \|U(t,\cdot)\|_{L^2(G)}
 \le |G|^{1/2}\sup_{\theta\in G}|U(t,\theta)|
 \le C H_*e^{1+\delta-2\beta\Lambda}.
\]
Since \(\beta>0\) is fixed, choose \(\Lambda_1\ge1\) so that
\(C e^{1+\delta-2\beta\Lambda}\le c_1/2\) whenever
\(\Lambda\ge\Lambda_1\). The norm on \(G\) is then at most half the
norm on the sphere. Subtracting the \emph{squared} norms shows that
at least three quarters of the mass lies in
\(G^c=\mathbb S^{n-1}\setminus G\). More precisely,
\[
\begin{aligned}
 \int_{G^c}|U(t,\theta)|^2\,d\theta
 &=\|U(t,\cdot)\|_{L^2(\mathbb S^{n-1})}^2
   -\|U(t,\cdot)\|_{L^2(G)}^2\\
 &\ge \tfrac34\|U(t,\cdot)\|_{L^2(\mathbb S^{n-1})}^2
 \ge \tfrac34 c_1^2 H_*^2 .
\end{aligned}
\]

By \eqref{eq:angular-cutoff}, every \(\theta\in G^c\) satisfies
\(\max_i v_i\cdot\theta\le b<3b\). Thus \(G^c\subset\omega\) and
\(\chi=1\) on \(G^c\). Since also \(\zeta=1\) on \(I_\Lambda\), we have
\(f=U\) on \(I_\Lambda\times G^c\). On this set, the bounds
\(\Lambda|t|\le1\), \(\Lambda t^2\le1/\Lambda\), and
\(\psi\ge-M\) imply
\[
 \Lambda\varphi=-\Lambda t-\epsilon\Lambda t^2+\kappa\Lambda\psi
 \ge -1-\epsilon/\Lambda-\kappa M\Lambda
 \ge -1-\epsilon-\kappa M\Lambda .
\]
Restricting the integral over \(\mathcal C\) to this set, we find
\[
\begin{aligned}
 \|e^{\Lambda\varphi}f\|_2^2
 &\ge \int_{I_\Lambda}\int_{G^c}
        e^{2\Lambda\varphi}|U(t,\theta)|^2\,d\theta\,dt\\
 &\ge e^{-2-2\epsilon}e^{-2\kappa M\Lambda}
       \int_{I_\Lambda}\tfrac34 c_1^2 H_*^2\,dt\\
 &=\frac{2}{\Lambda}\,\tfrac34 c_1^2 e^{-2-2\epsilon}
       H_*^2 e^{-2\kappa M\Lambda}.
\end{aligned}
\]
The factor \(2/\Lambda\) is the length of \(I_\Lambda\). Taking the
square root gives
\begin{equation}\label{eq:cutoff-lower}
 \|e^{\Lambda\varphi}f\|_2
 \ge c\Lambda^{-1/2}H_*e^{-\kappa M\Lambda}.
\end{equation}

Finally, discard the nonnegative gradient term in
\eqref{eq:carleman-cylinder} with \(\tau=\Lambda\). Taking square roots
and using \eqref{eq:cutoff-lower} and \eqref{eq:cutoff-error}, we get
\[
\begin{aligned}
 c\Lambda H_*e^{-\kappa M\Lambda}
 &\le \Lambda^{3/2}\|e^{\Lambda\varphi}f\|_2\\
 &\le C\|e^{\Lambda\varphi}\mathcal L f\|_2
 \le C\Lambda^{1+n/2}H_*e^{-3\kappa M\Lambda}.
\end{aligned}
\]
The first line uses \(\Lambda^{3/2}\Lambda^{-1/2}=\Lambda\).
Since \(H_*>0\), we may divide by \(c\Lambda H_*e^{-\kappa M\Lambda}\)
and absorb \(1/c\) into \(C\). This gives
\[
 1\le C\Lambda^{n/2}e^{-2\kappa M\Lambda}.
\]
The logarithm of the right-hand side is
\(\log C+(n/2)\log\Lambda-2\kappa M\Lambda\), which tends to
\(-\infty\) since \(\kappa M>0\) is fixed and
\(\log\Lambda/\Lambda\to0\). We may therefore choose
\(\Lambda_0\ge\max\{1,\tau_0,\Lambda_1\}\) so that the right-hand side
is strictly less than one for every \(\Lambda\ge\Lambda_0\).
All these choices depend only on \(n,\lambda,L,\sigma\).
This contradicts \eqref{eq:pinch}, so at some vertex \(p_{i_*}\) and
some radius \(r_*\in[h,a_1h]\) we have
\(N(p_{i_*},r_*)<(1-\delta)\Lambda\), as claimed.
\end{proof}

\begin{corollary}[The frequency threshold]\label{cor:threshold}
In Lemma~\ref{lem:flat} one may take \(\Lambda_0=3/2\) after adjusting
\(a_1,h_0,\delta\), still depending only on \(n,\lambda,L,\sigma\).
\end{corollary}

\noindent
The \hyperlink{proof-threshold}{proof} in Appendix~\ref{app:compactness}
uses compactness to treat the bounded range of frequencies left open
by the large-frequency argument above.

\section{Counting cubes of nearly maximal frequency}\label{sec:cubes}

Fix \(0<\varepsilon<s-(n-2)\) and a nonconstant solution \(u\).
We first count the subcubes in which the
frequency stays close to its maximum on the parent cube. Lemma~\ref{lem:flat}
relates this count to the number of small cubes that can meet a thin
neighborhood of an \((n-2)\)-plane.

Write \(B_t(S)=\{x:\dist(x,S)<t\}\). Divide a cube \(Q\) of side length
\(\ell\) into \(a^n\) equal half-open cubes \(q\), where \(a\ge2\) is an
integer. If \(q\) meets \(B_{\ell/a}(V)\) for an affine \((n-2)\)-plane \(V\),
then its diameter \(\sqrt n\,\ell/a\) gives
\(q\subset B_{(1+\sqrt n)\ell/a}(V)\). The projection of \(Q\) onto \(V\)
has \((n-2)\)-dimensional volume at most \(C_n\ell^{n-2}\), and each section
of this enlarged neighborhood perpendicular to \(V\) is a disk of area at
most \(C_n(\ell/a)^2\). Dividing the resulting volume bound by \(|q|\) gives
\begin{equation}\label{eq:choose-a}
 \#\{q:q\cap B_{\ell/a}(V)\ne\emptyset\}
 \le\frac{|Q\cap B_{(1+\sqrt n)\ell/a}(V)|}{(\ell/a)^n}
 \le C_n a^{n-2}\le a^{n-2+\varepsilon/4},
\end{equation}
where we fix \(a\) large enough for the last inequality.

Now suppose a finite set \(S\subset Q\) has a point outside
\(B_{\ell/a}(V)\) for every affine \((n-2)\)-plane \(V\). Start with any
\(p_0\in S\). After choosing \(p_0,\ldots,p_{i-1}\), their affine span
has dimension at most \(i-1\le n-2\). Extend that span to an
\((n-2)\)-plane \(V\), and choose \(p_i\in S\) at distance at least
\(\ell/a\) from \(V\). Since \(V\) contains the affine span of the
previous vertices, the distance to that span is at least the distance
to \(V\). Hence
\begin{equation}\label{eq:greedy-chords}
 d_i:=\dist\bigl(p_i,p_0+\operatorname{span}\{p_j-p_0:1\le j<i\}\bigr)
 \ge \ell/a,\qquad 1\le i\le n-1 .
\end{equation}
We verify the two geometric bounds in \eqref{eq:simplex} with
\(h=\ell\). First, all the vertices lie in \(Q\), so their pairwise
distances are bounded by the length of a diagonal of \(Q\). Thus
\[
 \max_{i,j}|p_i-p_j|\le \sqrt{n\ell^2}=\sqrt n\,h.
\]

For the volume bound, let \(\Delta_i=\operatorname{conv}\{p_0,\ldots,p_i\}\)
and \(V_i=\mathcal H^i(\Delta_i)\). Since \(d_i>0\), each new vertex
increases the dimension by one. In particular,
\(V_1=|p_1-p_0|=d_1\). For \(2\le i\le n-1\), the simplex \(\Delta_i\)
has base \(\Delta_{i-1}\) and height \(d_i\). Within the affine span of
\(\Delta_i\), the section parallel to the base at distance \(t\) toward
\(p_i\) is a copy of the base scaled by \(1-t/d_i\). Its
\((i-1)\)-dimensional volume is therefore \((1-t/d_i)^{i-1}V_{i-1}\).
Integrating these sections gives
\[
 V_i=V_{i-1}\int_0^{d_i}\left(1-\frac{t}{d_i}\right)^{i-1}dt
 =\frac{d_i}{i}\,V_{i-1}.
\]
Iterating and using \eqref{eq:greedy-chords}, we obtain
\[
 \mathcal H^{n-1}(\Delta_{n-1})
 =\frac{d_1\cdots d_{n-1}}{(n-1)!}
 \ge\frac{(\ell/a)^{n-1}}{(n-1)!}
 =\frac{a^{1-n}}{(n-1)!}\,h^{n-1}.
\]
Thus the second bound in \eqref{eq:simplex} holds with
\(\sigma=a^{1-n}/(n-1)!\). The ratio of the volume to \(h^{n-1}\)
has the same positive lower bound at every subdivision depth.

We fixed \(a\) in \eqref{eq:choose-a} using only \(n\) and
\(\varepsilon\). With \(\sigma=a^{1-n}/(n-1)!\), apply
Lemma~\ref{lem:flat} in the form given by
Corollary~\ref{cor:threshold}. From now on we take
\(\Lambda_0=3/2\) and use the corresponding \(a_1,h_0,\delta\)
for every cube. These constants depend only on
\(n,\lambda,L,\varepsilon\).

For a half-open cube \(Q\) of side length \(\ell(Q)\), define
\begin{equation}\label{eq:cube-frequency}
 N(Q)=\sup_{\substack{x\in Q\\0<r\le c\ell(Q)}}e^{Cr}N(x,r),
 \qquad c=\max\{2a_1\sqrt n,6/\lambda\},
\end{equation}
where \(C\) is the constant in \eqref{eq:identities}.
The first lower bound on \(c\) allows us to apply the simplex lemma
inside \(Q\). The second will let us compare heights at nearby centers
in the proof of Theorem~\ref{thm:main}.
We work in a compact subset of \(B_4\) and use cubes with
\(\ell(Q)\le h_0\). Take the side lengths small enough that the closed
ellipsoids \(x+J_x\overline B_{2c\ell(Q)}\), \(x\in\overline Q\), lie in \(B_4\),
that \eqref{eq:identities} holds on these radii, and that
\begin{equation}\label{eq:almost-mono-choice}
 e^{-Cr}\ge 1-\delta/4 \qquad(0<r\le c\ell(Q)).
\end{equation}
By \eqref{eq:identities} the supremum over radii at each center can be
taken at \(r=c\ell(Q)\). At this fixed radius both \(I(x,r)\) and \(H(x,r)\)
are continuous in \(x\) by \eqref{eq:coordinates}--\eqref{eq:frequency},
and the height is positive on \(\overline Q\). In particular \(N(Q)<\infty\).
The ranges of centers and radii in \eqref{eq:cube-frequency} are nested
under subdivision, so \(N(q)\le N(Q)\) for every subcube \(q\subset Q\).
Set \(\theta=1-\delta/4\).

\begin{lemma}\label{lem:count}
There is an integer \(a_m\ge2\) such that whenever \(N(Q)\ge\Lambda_0\),
the partition of \(Q\) into \(a_m^n\) equal subcubes satisfies
\begin{equation}\label{eq:high-children}
 \#\{q:N(q)\ge\theta N(Q)\}\le a_m^{n-2+\varepsilon/2}.
\end{equation}
\end{lemma}

\begin{proof}
Subdivide \(Q\) successively into \(a^n\) equal cubes at each step.
Choose an integer \(J_0\) with \(a^{J_0}\ge c\). We will take
\(a_m=a^J\) for a sufficiently large \(J>J_0\). Monotonicity lets us use
the same radius \(r_* =c\ell(Q)a^{-J}\) for all depth-\(J\) cubes.
For every such cube \(q\) with \(N(q)\ge\theta N(Q)\), choose
\begin{equation}\label{eq:witness}
 p_q\in q,\qquad e^{Cr_*}N(p_q,r_*)\ge (1-\delta/2)N(Q).
\end{equation}
Such a choice follows from the supremum in \eqref{eq:cube-frequency}
because \(1-\delta/2<\theta\).

Consider an intermediate cube \(Q'\) at depth \(j<J-J_0\), with side
length \(h=\ell(Q)a^{-j}\). The choice \(a^{J_0}\ge c\) gives
\[
 \frac{r_*}{h}
 =\frac{c\ell(Q)a^{-J}}{\ell(Q)a^{-j}}
 =c\,a^{j-J}\le a^{J_0+j-J}\le1.
\]
Thus \(r_*\le h\). For every chosen \(p_q\in Q'\)
and \(h\le r\le a_1h\), monotonicity of the corrected
frequency at \(p_q\) gives
\[
 N(p_q,r)\ge e^{-Cr}e^{Cr_*}N(p_q,r_*)
 \ge (1-\delta/4)(1-\delta/2)N(Q).
\]
Also \(r\le c\ell(Q)\) and \(p_q\in Q\), so \(N(p_q,r)\le N(Q)\).
Together these inequalities give
\begin{equation}\label{eq:witness-frequency}
 (1-\delta)N(Q)\le N(p_q,r)\le N(Q),\qquad h\le r\le a_1h .
\end{equation}
Let \(S_{Q'}\) be the set of chosen points \(p_q\) in \(Q'\).
Suppose that no affine \((n-2)\)-plane \(V\) satisfies
\(S_{Q'}\subset B_{h/a}(V)\). Then for every such \(V\) we can choose
a point \(p_q\in S_{Q'}\), possibly depending on \(V\), with
\(\dist(p_q,V)\ge h/a\). This is precisely the hypothesis of the
construction in \eqref{eq:greedy-chords} with \(\ell=h\). It gives
\(n\) points of \(S_{Q'}\) forming a simplex as in \eqref{eq:simplex}.
The radii and ellipsoids satisfy \eqref{eq:simplex-balls}.
Lemma~\ref{lem:flat}, with \(\Lambda=N(Q)\), would give a vertex and a
radius at which the lower bound in \eqref{eq:witness-frequency} fails.
This contradiction yields an affine \((n-2)\)-plane \(V_{Q'}\) such that
\[
 \dist(p_q,V_{Q'})<h/a \qquad\text{for every }p_q\in S_{Q'}.
\]
Thus every child of \(Q'\) containing a chosen point meets the same
neighborhood \(B_{h/a}(V_{Q'})\).

For \(0\le j\le J\), let \(M_j\) be the number of cubes at depth \(j\)
containing at least one of the points \(p_q\) chosen in \eqref{eq:witness}.
We use this same set of points at every depth. Since \(Q\) is the only
cube at depth zero, \(M_0\le1\). Each cube counted by \(M_{j+1}\) has
a unique parent counted by \(M_j\).

For \(0\le j<J-J_0\), apply \eqref{eq:choose-a} to each such parent
\(Q'\) with \(\ell=h\) and \(V=V_{Q'}\). At most
\(a^{n-2+\varepsilon/4}\) of its children meet \(B_{h/a}(V_{Q'})\).
The plane may vary with the parent, but the bound is uniform. Summing
over the parents and iterating the resulting inequality gives
\[
 M_{j+1}\le a^{n-2+\varepsilon/4}M_j
 \quad(0\le j<J-J_0),\qquad
 M_{J-J_0}\le a^{(J-J_0)(n-2+\varepsilon/4)}M_0.
\]

For the last \(J_0\) subdivisions, the comparison \(r_*\le h\) used
in \eqref{eq:witness-frequency} need not hold at every step. We use
only the fact that each parent has \(a^n\) children. Thus
\[
 M_{j+1}\le a^n M_j
 \quad(J-J_0\le j<J),\qquad
 M_J\le (a^n)^{J_0}M_{J-J_0}.
\]
At depth \(J\) we chose one point in each cube \(q\) satisfying
\(N(q)\ge\theta N(Q)\). Since these cubes form part of a half-open
partition, each chosen point belongs to exactly one depth-\(J\) cube.
Hence \(M_J\) equals the count in \eqref{eq:high-children}. Combining
the two estimates and using \(M_0\le1\), we obtain
\[
\begin{aligned}
 M_J
 &\le a^{(J-J_0)(n-2+\varepsilon/4)}a^{nJ_0}\\
 &=a^{J(n-2+\varepsilon/4)}
   a^{J_0[n-(n-2+\varepsilon/4)]}\\
 &=a^{J(n-2+\varepsilon/4)}a^{J_0(2-\varepsilon/4)}.
\end{aligned}
\]
The second factor is independent of \(J\). To bound it by
\(a^{J\varepsilon/4}\), it suffices to choose \(J>J_0\) so that
\[
 J_0(2-\varepsilon/4)\le J\varepsilon/4,
 \qquad\text{equivalently}\qquad
 J\ge J_0\left(\frac{8}{\varepsilon}-1\right).
\]
Since \(J_0\) and \(\varepsilon\) are fixed, we can choose such an
integer \(J\) independently of \(Q\) and \(u\). Recalling \(a_m=a^J\),
we conclude that
\[
 M_J\le a^{J(n-2+\varepsilon/4)}a^{J\varepsilon/4}
 =a^{J(n-2+\varepsilon/2)}
 =a_m^{n-2+\varepsilon/2}.
\]
This proves \eqref{eq:high-children}.
\end{proof}

\subsection*{Choosing one sequence of cubes}
Fix \(\varepsilon=(s-n+2)/2\) in the preceding construction and put
\(d=n-2+\varepsilon/2<s\). The proof of Lemma~\ref{lem:count} works for
every sufficiently large \(J\). We may therefore fix \(a_m=a^J\) and
then \(p>1\) so that
\begin{equation}\label{eq:chain-choices}
 a_m^{d-s}\le\tfrac14,\qquad
 2a_m^{n-s}\theta^p\le\tfrac12 .
\end{equation}
The first choice uses \(d<s\), and the second uses \(0<\theta<1\).
A child will now mean one of the \(a_m^n\) equal subcubes of a cube.

For each cube \(Q\), write
\[
 D(Q)=\frac{\mathcal H^s_\infty(E\cap Q)}{\ell(Q)^s}.
\]
A ball of radius \(\sqrt n\,\ell(Q)\) covers \(Q\), so
\(0\le D(Q)\le n^{s/2}\). By combining covers of the sets \(E\cap q\)
over the children \(q\) of \(Q\), we obtain
\begin{equation}\label{eq:child-content}
 \sum_{q} D(q)\ge a_m^sD(Q).
\end{equation}
Only subadditivity of the content in \eqref{eq:content} is used here.

\begin{lemma}\label{lem:chain}
Let \(Q_0\) satisfy the size and containment conditions of
\eqref{eq:cube-frequency}--\eqref{eq:almost-mono-choice}, with
\(D(Q_0)\ge D_*>0\). There is a finite sequence of nested cubes
\(Q_0\supset\cdots\supset Q_k\), each a child of the preceding one,
such that \(D(Q_j)>0\) for every \(j\) and
\begin{equation}\label{eq:chain-conclusion}
 N(Q_k)<\tfrac32,\qquad
 \sum_{j=0}^{k-1}N(Q_j)\le C N(Q_0).
\end{equation}
Here \(C\) depends only on \(n,\lambda,L,s,D_*\).
\end{lemma}

\begin{proof}
Suppose that \(D(Q)>0\) and \(N(Q)\ge3/2\). We claim that some child
\(q\) with \(D(q)>0\) satisfies
\begin{equation}\label{eq:chain-step}
 \frac{N(q)^p}{D(q)}\le \frac12\,\frac{N(Q)^p}{D(Q)} .
\end{equation}
Call a child marked if \(N(q)\ge\theta N(Q)\), and let
\(\mathcal M(Q)\) be the set of marked children. Since
\(N(Q)\ge\Lambda_0=3/2\), Lemma~\ref{lem:count} gives
\(\#\mathcal M(Q)\le a_m^{n-2+\varepsilon/2}=a_m^d\).

If some marked child satisfies \(D(q)\ge2D(Q)\), choose that child.
Then \eqref{eq:chain-step} follows from \(N(q)\le N(Q)\).

Otherwise, \(D(q)<2D(Q)\) for every \(q\in\mathcal M(Q)\).
Replacing each summand by this common upper bound and then using
the count from Lemma~\ref{lem:count}, we obtain
\[
 \sum_{q\in\mathcal M(Q)}D(q)
 \le \sum_{q\in\mathcal M(Q)}2D(Q)
 = 2D(Q)\,\#\mathcal M(Q)
 \le 2a_m^d D(Q).
\]
By \eqref{eq:chain-choices}, \(a_m^{d-s}\le1/4\), so
\(2a_m^d D(Q)=2a_m^{d-s}a_m^sD(Q)\le\tfrac12 a_m^sD(Q)\).
Thus the marked children contribute at most half of the lower bound
in \eqref{eq:child-content}.
If every unmarked child had \(D(q)<\tfrac12 a_m^{s-n}D(Q)\), their
total contribution would be strictly less than
\(\tfrac12 a_m^sD(Q)\), since there are at most \(a_m^n\) of them.
This would contradict \eqref{eq:child-content}. Hence some unmarked
child satisfies
\[
 D(q)\ge\tfrac12 a_m^{s-n}D(Q),\qquad N(q)<\theta N(Q).
\]
For this child the ratio in \eqref{eq:chain-step} is at most
\(2a_m^{n-s}\theta^p N(Q)^p/D(Q)\), which gives the claim by
\eqref{eq:chain-choices}.

Starting at \(Q_0\), choose such a child whenever \(N(Q_j)\ge3/2\).
Iterating \eqref{eq:chain-step} and using the upper bound on \(D\)
gives, at every reached level,
\[
 N(Q_j)\le
 2^{-j/p}\left(\frac{D(Q_j)}{D(Q_0)}\right)^{1/p}N(Q_0)
 \le 2^{-j/p}\left(\frac{n^{s/2}}{D_*}\right)^{1/p}N(Q_0).
\]
The last expression tends to zero, so the procedure must stop.
Summing this geometric bound proves \eqref{eq:chain-conclusion}.
If \(N(Q_0)<3/2\), take \(k=0\) and interpret the sum as zero.
\end{proof}

\section{The gradient estimate}\label{sec:gradient}
Write \(g=|\nabla u|\) and \(K_x(r)=H(x,r)^{1/2}\), so that at a
simplex vertex \(p_i\) this is the quantity denoted by \(K_i(r)\).
The reason for stopping below \(3/2\) is the following estimate.
There are \(r_{\mathrm{low}},c_{\mathrm{low}}>0\), depending only on
\(n,\lambda,L\), such that for a nonconstant solution,
\begin{equation}\label{eq:low-gradient}
 N(x,r)\le\tfrac32
 \quad\Longrightarrow\quad
 g(x)\ge c_{\mathrm{low}}\,\frac{K_x(r)}{r},
 \qquad 0<r\le r_{\mathrm{low}},\quad
 x+J_x\overline B_r\subset B_4 .
\end{equation}
We prove \eqref{eq:low-gradient} in Lemma~\ref{lem:low-gradient}
of Appendix~\ref{app:compactness}. The key point is that a harmonic
function with \(v(0)=0\) and \(\nabla v(0)=0\) satisfies
\(v(y)=O(|y|^2)\) near the origin, whereas the frequency bound
forces its normalized height to decay no faster than \(t^{3/2}\)
after taking the square root.

\begin{proof}[Proof of Theorem~\ref{thm:main}]
\emph{1. The initial cube.}
By \eqref{eq:sets}, \(\overline E\subset\overline B_{4-\rho}\).
The theorem is immediate for constant \(u\). Otherwise unique
continuation gives \(\sup_{B_1}g>0\). Since \(u\) solves
\eqref{eq:equation} in \(B_5\), we have
\(0<\sup_{B_4}g<\infty\). Dividing \(u\) by this supremum, we
normalize \(\sup_{B_4}g=1\).
Choose \(x_*\in\overline B_1\) maximizing \(g\) there. Continuity gives
\(g(x_*)=\sup_{B_1}g>0\). Set
\begin{equation}\label{eq:global-doubling}
 \Lambda=1+\log\frac{1}{g(x_*)}\ge1 .
\end{equation}




\smallskip\noindent
With \(c\) as in \eqref{eq:cube-frequency}, choose a grid of half-open
cubes of side \(\ell\) so small
that the size conditions in the cube construction hold and
\[
 \ell\le\min\{1,r_{\mathrm{low}}\},\qquad
 (\sqrt n+2c/\sqrt\lambda)\ell<\rho/4 .
\]
Put \(R=c\ell\), taking \(2R\) small enough for \eqref{eq:identities}.
For every \(y\in\overline B_{4-\rho+\sqrt n\,\ell}\) we have
\(y+J_y\overline B_{2R}\subset B_4\) since \(\|J_y\|\le1/\sqrt\lambda\).

Take the standard grid \(\ell(k+[0,1)^n)\), \(k\in\mathbb Z^n\).
Let \(\mathcal G\) consist of the cubes meeting
\(\overline B_{4-\rho}\), and set \(N_*=\#\mathcal G\).
Each such cube has diameter \(\sqrt n\,\ell\), so its closure lies in
\(\overline B_{4-\rho+\sqrt n\,\ell}\) and the preceding ellipsoid
inclusion holds at every point of its closure. Since these half-open
cubes are disjoint and lie in \(B_4\), we have \(N_*\ell^n\le |B_4|\).
All the restrictions on \(\ell\) above depend only on
\(n,\lambda,L,s,\rho\). Once we fix such an \(\ell\), the grid and
the ball \(\overline B_{4-\rho}\) determine \(N_*\) independently
of \(u\) and \(E\).

Every point of \(E\subset\overline B_{4-\rho}\) belongs to a cube
in \(\mathcal G\). Combining ball covers of the pieces \(E\cap Q\)
gives a cover of \(E\). Thus, by \eqref{eq:sets} and subadditivity
of Hausdorff content,
\[
 m\le\mathcal H^s_\infty(E)
 \le\sum_{Q\in\mathcal G}\mathcal H^s_\infty(E\cap Q)
 \le N_*\max_{Q\in\mathcal G}\mathcal H^s_\infty(E\cap Q).
\]
Choose \(Q_0\) attaining this finite maximum. Then
\(\mathcal H^s_\infty(E\cap Q_0)\ge m/N_*\). Dividing by
\(\ell(Q_0)^s=\ell^s\) gives the lower bound required in
Lemma~\ref{lem:chain},
\[
 D(Q_0)=\frac{\mathcal H^s_\infty(E\cap Q_0)}{\ell^s}
 \ge D_*:=\frac{m}{N_*\ell^s}>0 .
\]

\smallskip\noindent\emph{2. Control at the initial scale.}
We claim that
\begin{equation}\label{eq:macro}
 K_x(\ell)\ge e^{-C\Lambda}\quad(x\in Q_0),
 \qquad N(Q_0)\le C\Lambda .
\end{equation}
Write \(\widehat N_y(t)=e^{C_0t}N(y,t)\), where \(C_0\) denotes the
fixed constant in the exponential in \eqref{eq:cube-frequency}. For
\(y\in\overline B_{4-\rho+\sqrt n\,\ell}\), monotonicity of
\(\widehat N_y\) and \eqref{eq:height-growth} give
\begin{equation}\label{eq:two-intervals}
 \begin{aligned}
 \log\frac{K_y(R)}{K_y(\ell)}
 &\le (\log c)\widehat N_y(R)+CR,\\
 \log\frac{K_y(2R)}{K_y(R)}
 &\ge e^{-2C_0R}(\log 2)\widehat N_y(R)-CR .
 \end{aligned}
\end{equation}
Indeed \(N(y,t)\le\widehat N_y(R)\) on \([\ell,R]\), while
\(N(y,t)\ge e^{-2C_0R}\widehat N_y(R)\) on \([R,2R]\).
Multiplying the second inequality by
\(B=e^{2C_0R}\log c/\log 2\) and eliminating \(\widehat N_y(R)\)
gives, with \(\eta=1/(1+B)\),
\[
 K_y(R)\le C K_y(\ell)^\eta K_y(2R)^{1-\eta}
          \le C K_y(\ell)^\eta .
\]
For the last inequality, \(\sup_{B_4}g=1\) gives
\(|u(y+J_y w)-u(y)|\le\lambda^{-1/2}|w|\) for \(|w|\le2R\),
and hence \(K_y(2R)\le CR\).

Join \(x\in Q_0\) to \(x_*\) by a segment with
\(k_0\le\lceil8/\ell\rceil\) steps of length at most \(\ell\).
The segment lies in \(\overline B_{4-\rho+\sqrt n\,\ell}\) by convexity
and \(\rho\le3\). For two consecutive points \(y,z\), if \(|w|\le\ell\),
then
\[
 |J_y^{-1}(z+J_z w-y)|
 \le\lambda^{-1/2}(1+\lambda^{-1/2})\ell
 \le 2\ell/\lambda\le R/3 .
\]
Here we used \(c\ge6/\lambda\). By \eqref{eq:interior} with radius
\(R\) and margin \(R/2\), the differences of both \(u(z+J_z w)\)
and \(u(z)\) from \(u(y)\) are bounded by \(C K_y(R)\). Thus
\[
 K_z(\ell)\le C K_y(R)\le C K_y(\ell)^\eta .
\]
At \(x_*\), \eqref{eq:interior} with radius \(\ell\) and margin
\(\ell/2\), together with
\(\nabla u_{x_*}(0)=J_{x_*}\nabla u(x_*)\), yields
\[
 \ell g(x_*)\le C K_{x_*}(\ell)\le C K_x(\ell)^{\eta^{\,k_0}} .
\]
Since \(\ell\) is fixed and \(\eta^{\,k_0}\) is bounded away from zero,
taking logarithms proves the first part of \eqref{eq:macro}.
For the second, \eqref{eq:height-growth} and \(N\ge0\) give
\(K_x(R)\ge e^{-CR}K_x(\ell)\). The second line of
\eqref{eq:two-intervals} and \(K_x(2R)\le CR\) now yield
\(\widehat N_x(R)\le C\Lambda\). Taking the supremum over \(x\in Q_0\)
proves \eqref{eq:macro}.

\smallskip\noindent\emph{3. One point of \(E\).}
Apply Lemma~\ref{lem:chain} to \(Q_0\). Since \(D(Q_k)>0\), we can
choose \(x\in E\cap Q_k\). Keep this same center at every scale and
put \(r_j=\ell(Q_j)=a_m^{-j}\ell\). For \(0\le j<k\) we have
\(x\in Q_j\) and \(N(x,t)\le N(Q_j)\) for \(r_{j+1}\le t\le r_j\).
By \eqref{eq:height-growth},
\[
 \log\frac{K_x(r_j)}{K_x(r_{j+1})}
 \le \int_{r_{j+1}}^{r_j} N(x,t)\,\frac{dt}{t}
       +C(r_j-r_{j+1})
 \le (\log a_m)N(Q_j)+C(r_j-r_{j+1}).
\]
Summing, then using \eqref{eq:chain-conclusion} and \eqref{eq:macro},
we get
\[
 \log\frac{K_x(\ell)}{K_x(r_k)}
 \le (\log a_m)\sum_{j=0}^{k-1}N(Q_j)+C(\ell-r_k)
 \le C\Lambda .
\]
In particular \(K_x(r_k)\ge e^{-C\Lambda}\). Since
\(N(x,r_k)\le N(Q_k)<3/2\) and \(r_k\le\min\{1,r_{\mathrm{low}}\}\),
\eqref{eq:low-gradient} gives
\[
 \sup_E g\ge g(x)\ge c_{\mathrm{low}}\,K_x(r_k)/r_k
                      \ge e^{-C\Lambda}>0 .
\]
This proves the assertion about vanishing on \(E\). Increasing \(C\)
so that \(C>1\) and substituting \eqref{eq:global-doubling} gives
\(g(x_*)\le e\,(\sup_E g)^{1/C}\) under our normalization. With
\(\gamma=1/C\), restoring the factor \(\sup_{B_4}g\) yields
\[
 \sup_{B_1}g
 \le e\,(\sup_E g)^\gamma(\sup_{B_4}g)^{1-\gamma}.
\]
All constants depend only on \(n,\lambda,L,s,m,\rho\), as required.
\end{proof}

\section{A Carleman estimate on a Euclidean annular sector}\label{sec:carleman}

We now prove the estimate used in Section~\ref{sec:simplex} to control
the cutoff errors in the proof of Lemma~\ref{lem:flat}. We state it
in Euclidean coordinates and derive its equivalent form on the
cylinder in \eqref{eq:carleman-cylinder}.

Fix \(0<r_-<r_+<\infty\), a reference radius \(r_0>0\), and an open set
\(\omega\subset\mathbb S^{n-1}\). Write \(r=|x|\), \(\theta=x/r\), and set
\[
 \mathcal A=\{x\in\mathbb R^n:r_-<|x|<r_+,\ x/|x|\in\omega\}.
\]
On \(\mathcal A\) consider the Euclidean operator
\[
 Pv=\diver_x(A\nabla_x v)+b_E\cdot\nabla_x v+c_Ev ,
\]
where \(A\) is real, symmetric and locally Lipschitz. All derivatives of
\(A\) below are taken in Cartesian coordinates.

\begin{lemma}\label{lem:carleman}
Let \(M,\sigma_1>0\) and \(\epsilon,\eta\ge0\). Suppose that on \(\mathcal A\)
\[
 |A-I|+r|\nabla_x A|\le\eta,\qquad
 r|b_E|+r^2|c_E|\le M \qquad\text{almost everywhere}.
\]
Let \(\psi\in C^3(\omega)\) satisfy \(\|\psi\|_{C^3(\omega)}\le M\) and
\(D^2_\theta\psi\ge\sigma_1 g_{\mathbb S^{n-1}}\), where \(D^2_\theta\)
is the Hessian for the round metric. Define
\begin{equation}\label{eq:carleman-data}
 \Phi(x)=-\log(r/r_0)-\epsilon\bigl(\log(r/r_0)\bigr)^2
               +\kappa\psi(x/r),
 \qquad \sup_{r_-<r<r_+}2\epsilon|\log(r/r_0)|\le\tfrac14 .
\end{equation}
There exist \(\kappa_0,c_0>0\), depending only on \(n,M,\sigma_1\), such that
if \(0<\kappa\le\kappa_0\) and \(\epsilon+\eta\le c_0\kappa\sigma_1\), then
every real, compactly supported \(v\in W^{2,2}(\mathcal A)\) satisfies
\begin{equation}\label{eq:carleman-euclidean}
\begin{aligned}
 &\tau\int_{\mathcal A} r^{2-n}|\nabla_x(e^{\tau\Phi}v)|^2\,dx
      +\tau^3\int_{\mathcal A}r^{-n}|e^{\tau\Phi}v|^2\,dx\\
 &\hspace{35mm}\le C\int_{\mathcal A} r^{4-n}|e^{\tau\Phi}Pv|^2\,dx
 \qquad(\tau\ge\tau_0).
\end{aligned}
\end{equation}
The constants \(C,\tau_0\) depend only on \(n,M,\sigma_1,\kappa\).
\end{lemma}

\begin{proof}
Take \(v\in C_c^\infty(\mathcal A)\) real.
\emph{Change to logarithmic polar coordinates.}
Set \(t=\log(r/r_0)\), \(J=(\log(r_-/r_0),\log(r_+/r_0))\), and
\(\Xi(t,\theta)=r_0e^t\theta\). Since \(dr=r\,dt\), the Euclidean metric
and volume element in these coordinates are
\[
 dr^2+r^2g_{\mathbb S^{n-1}}=r^2g,\qquad
 g=dt^2+g_{\mathbb S^{n-1}},\qquad
 dx=r^{n-1}dr\,d\theta=r^n\,dt\,d\theta ,
\]
where \(d\theta\) is spherical volume. In the rest of the proof \(\nabla\),
\(\diver\), and \(\Delta\) refer to \(g\), and the \(L^2\) norms use
\(dt\,d\theta\).

Write \(D=\nabla_\theta\) for the spherical gradient and
\(\Pi_\theta=I-\theta\otimes\theta\) for the orthogonal projection
onto \(T_\theta\mathbb S^{n-1}=\theta^\perp\).
For a differentiable scalar function \(w\) on \(\mathcal A\), put
\(\widehat w(t,\theta)=w(r\theta)\), where \(r=r_0e^t\).
Since \(\partial_t r=r\), the radial derivative satisfies
\(\partial_t\widehat w=r\,\theta\cdot\nabla_x w(r\theta)\).
For the angular derivative, let \(\theta(s)\) be a curve on the sphere
with \(\theta(0)=\theta\) and \(\theta'(0)=V\in\theta^\perp\).
Keeping \(r\) fixed gives
\[
 \langle D\widehat w,V\rangle
 =\left.\frac{d}{ds}w(r\theta(s))\right|_{s=0}
 =r\,\nabla_x w(r\theta)\cdot V .
\]
Since this holds for every \(V\in\theta^\perp\), we have
\(D\widehat w=r\Pi_\theta\nabla_x w(r\theta)\).
Adding the radial and tangential components of \(\nabla_x w\) yields
\[
 \nabla_x w(r\theta)
 =\frac{1}{r}\bigl(\theta\,\partial_t\widehat w+D\widehat w\bigr).
\]
Since \(D\widehat w\) is perpendicular to \(\theta\), we have
\[
 r^2|\nabla_x w(r\theta)|^2
 =|\partial_t\widehat w|^2+|D\widehat w|^2
 =|\nabla\widehat w|_g^2 .
\]
Here \(\nabla=\nabla_g\) denotes the gradient on the cylinder
\(J\times\omega\) with the product metric \(g=dt^2+g_{\mathbb S^{n-1}}\).
Explicitly,
\[
 \boxed{\nabla\widehat w
 =(\partial_t\widehat w)\,\partial_t+\nabla_\theta\widehat w},
 \qquad \nabla_\theta\widehat w=D\widehat w .
\]
The first term is the derivative in the logarithmic radial variable
\(t\) times the unit vector \(\partial_t\). The second is the spherical
gradient at fixed \(t\). These two components are orthogonal in \(g\),
which gives the last equality above.

\smallskip\noindent\emph{The coefficients in polar coordinates.}
Put \(f=v\circ\Xi\) and \(\widehat A=A(r\theta)\). Relative to the
splitting \(\mathbb R\partial_t\oplus T_\theta\mathbb S^{n-1}\),
define the symmetric coefficient tensor \(a\) by
\[
 a=\begin{pmatrix}\alpha&\beta^{\mathsf T}\\ \beta&A_T\end{pmatrix},
 \qquad
 \begin{aligned}
 \alpha&=\theta\cdot\widehat A\theta,\\
 \beta&=\Pi_\theta\widehat A\theta,\\
 A_T&=\left.\Pi_\theta\widehat A\Pi_\theta\right|_{\theta^\perp}.
 \end{aligned}
\]
For \(h\in C_c^\infty(\mathcal A)\), put \(\widehat h=h\circ\Xi\).
The polar gradient formula and symmetry of \(A\) give
\[
\begin{aligned}
 r^2\langle A\nabla_x v,\nabla_x h\rangle(r\theta)
 &=\big\langle\widehat A(\theta\,\partial_t f+Df),
                   \theta\,\partial_t\widehat h+D\widehat h\big\rangle\\
 &=\alpha\,\partial_t f\,\partial_t\widehat h
   +\partial_t f\,\langle\beta,D\widehat h\rangle\\
 &\quad+\partial_t\widehat h\,\langle\beta,Df\rangle
   +\langle A_T Df,D\widehat h\rangle\\
 &=\langle a\nabla f,\nabla\widehat h\rangle_g .
\end{aligned}
\]
Since \(dx=r^n\,dt\,d\theta\), it follows that
\[
 \int_{\mathcal A}\langle A\nabla_x v,\nabla_x h\rangle\,dx
 =\int_{J\times\omega}r^{n-2}\langle a\nabla f,\nabla\widehat h\rangle_g
 \,dt\,d\theta .
\]
Both test functions vanish near the corresponding boundaries. Moving
the derivative off \(h\) on the left and off \(\widehat h\) on the
right gives
\[
 -\int_{\mathcal A}h\,\diver_x(A\nabla_x v)\,dx
 =-\int_{J\times\omega}\widehat h\,
         \diver(r^{n-2}a\nabla f)\,dt\,d\theta .
\]
Changing variables on the left, cancelling the minus signs and using
the arbitrariness of \(\widehat h\) gives
\[
 r^n[\diver_x(A\nabla_x v)]\circ\Xi=\diver(r^{n-2}a\nabla f)
\]
in the weak sense. Dividing by \(r^{n-2}\) and using
\(\nabla(r^{n-2})=(n-2)r^{n-2}\partial_t\) and the symmetry of \(a\)
yields
\[
\begin{aligned}
 r^2[\diver_x(A\nabla_x v)]\circ\Xi
 &=r^{2-n}\diver(r^{n-2}a\nabla f)\\
 &=\diver(a\nabla f)+(n-2)\langle a\partial_t,\nabla f\rangle_g .
\end{aligned}
\]
For the first-order term, write \(\widehat b_E=b_E\circ\Xi\). Then
\[
 r^2(b_E\cdot\nabla_x v)(r\theta)
 =r\bigl((\widehat b_E\cdot\theta)\partial_t f
          +\langle\Pi_\theta\widehat b_E,Df\rangle\bigr).
\]
Consequently,
\begin{equation}\label{eq:carleman-pullback}
\begin{aligned}
 \mathcal L f&=r^2(Pv)\circ\Xi=\diver(a\nabla f)+b\cdot\nabla f+cf,\\
 b&=(n-2)a\partial_t
     +r\bigl((\widehat b_E\cdot\theta)\partial_t+\Pi_\theta\widehat b_E\bigr),\\
 c&=r^2(c_E\circ\Xi).
\end{aligned}
\end{equation}

When \(\widehat A=I\), the three blocks are \(1,0,I_{\theta^\perp}\).
Thus the blocks of \(a-I\) are given by the same formulas with
\(\widehat A\) replaced by \(\widehat A-I\). The derivatives of \(r\theta\)
in the directions \(\partial_t\) and \(V\in\theta^\perp\) are \(r\theta\)
and \(rV\), respectively. Thus for \(|V|=1\), the chain rule bounds
each corresponding derivative of \(\widehat A\) by \(r|\nabla_x A(r\theta)|\).
The ordinary derivatives of \(\theta\) and \(\Pi_\theta\) along \(V\) are
\(V\) and \(-V\otimes\theta-\theta\otimes V\), respectively.
Applying the product rule and projecting the angular indices onto
\(\theta^\perp\) to take covariant derivatives gives, almost everywhere,
\[
 |a-I|+|\nabla a|
 \le C(n)\bigl(|A(r\theta)-I|+r|\nabla_x A(r\theta)|\bigr)
 \le C(n)\eta .
\]
Taking \(c_0,\kappa_0\) small enough that \(\eta\le1\), we also have
\(\|b\|_\infty+\|c\|_\infty\le C(n)(1+M)\) by
\eqref{eq:carleman-pullback}.

Set \(\varphi=\Phi\circ\Xi\). The gradient formula applied to
\(w=e^{\tau\Phi}v\) gives
\(|\nabla(e^{\tau\varphi}f)|=r\bigl(|\nabla_x(e^{\tau\Phi}v)|\circ\Xi\bigr)\).
Together with \(dt\,d\theta=r^{-n}dx\) and
\eqref{eq:carleman-pullback}, this turns the three integrals in
\eqref{eq:carleman-euclidean} exactly into the terms of
\begin{equation}\label{eq:carleman-cylinder}
 \tau\|\nabla(e^{\tau\varphi}f)\|_2^2+\tau^3\|e^{\tau\varphi}f\|_2^2
 \le C\|e^{\tau\varphi}\mathcal L f\|_2^2 .
\end{equation}

\smallskip\noindent\emph{Derivatives of the weight.}
Write \(\Delta_\theta=\diver_\theta D\) and
\(\varphi(t,\theta)=-t-\epsilon t^2+\kappa\psi(\theta)\).
Set \(p(t)=\partial_t\varphi=-1-2\epsilon t\). For every
\(s\partial_t+V\), the differential of the weight is
\(sp+\kappa\langle D\psi,V\rangle_{\mathbb S^{n-1}}\). Its gradient
in the product metric is therefore \(p\partial_t+\kappa D\psi\).
The product volume is independent of \(t\), so the divergence of
\(p\partial_t\) is \(p'\), while that of \(D\psi\) is
\(\Delta_\theta\psi\). Finally \(p'=-2\epsilon\) is constant and
\(\Delta_\theta\psi\) depends only on \(\theta\). We obtain
\[
 \nabla\varphi=p\,\partial_t+\kappa D\psi,\qquad
 \Delta\varphi=p'+\kappa\Delta_\theta\psi,\qquad
 \nabla\Delta\varphi=\kappa D\Delta_\theta\psi .
\]
In particular \(3/4\le |p|\le 5/4\). Applying the product rule twice
to \(f=e^{-\tau\varphi}z\) gives
\begin{equation}\label{eq:carleman-conjugation}
\begin{gathered}
 z=e^{\tau\varphi}f,\qquad X=a\nabla\varphi,\qquad
 q=\langle a\nabla\varphi,\nabla\varphi\rangle,\\
 Sz=\diver(a\nabla z)+\tau^2qz,\qquad
 Tz=-2\tau X\cdot\nabla z-\tau(\Delta\varphi)z,\\
 e^{\tau\varphi}\mathcal L f-(S+T)z
 =-\tau(\diver X-\Delta\varphi)z+b\cdot\nabla z
       -\tau(b\cdot\nabla\varphi)z+cz .
\end{gathered}
\end{equation}
\smallskip\noindent\emph{Integration by parts on the cylinder.}
We use the usual scalar integration by parts formula
\[
 \int (\diver F)w=-\int F\cdot\nabla w
 \qquad\text{when \(wF\) has compact support in \(J\times\omega\)}.
\]
Indeed, in local coordinates with volume element \(m\,dx\), write
\(F=\sum_i F_i\partial_i\). Then
\(\diver F=m^{-1}\partial_i(mF_i)\), so for a product supported in
the coordinate patch the formula is just
\[
 \int \partial_i(mF_i)w\,dx=-\int mF_i\,\partial_i w\,dx .
\]
A partition of unity gives the formula on the cylinder. The same
argument applies on \(\omega\) for each fixed \(t\).

We expand the products in components after using this formula.
At the point of calculation we choose angular coordinates in which the
metric is the identity and its first derivatives vanish. For example,
after rotating the point to the north pole, use
\(\theta=(y,\sqrt{1-|y|^2})\) near \(y=0\). The angular metric is
\[
 g_{\alpha\beta}(y)=\delta_{\alpha\beta}
           +\frac{y_\alpha y_\beta}{1-|y|^2}.
\]
Thus at \(y=0\) the product rule uses ordinary partial derivatives,
including when differentiating an inner product. Write
\(z_i=\partial_i z\), \(z_{ij}=\partial_i\partial_j z\), and similarly
for other scalars. Repeated Greek indices run over the angular
coordinates \(1,\ldots,n-1\). Repeated Latin indices also include
\(0\), with \(\partial_0=\partial_t\). All component expressions below
are evaluated at the point in these coordinates.

\smallskip\noindent\emph{Angular integration by parts.}
First take \(a=I\) to identify the term that controls \(Dz\).
The angular part of \(T\) is then
\[
 T_\theta z=-2\tau\kappa\psi_\beta z_\beta
             -\tau\kappa(\Delta_\theta\psi)z .
\]
Fix \(t\) and integrate over \(\omega\) with spherical volume measure.
Since \(z\) has compact support, integrating the first term of
\(2\langle\Delta_\theta z,T_\theta z\rangle\) by parts gives
\begin{align*}
 -4\tau\kappa\int(\Delta_\theta z)\psi_\beta z_\beta
 &=4\tau\kappa\int z_\alpha
       (\psi_{\alpha\beta}z_\beta+\psi_\beta z_{\alpha\beta})\\
 &=4\tau\kappa\int\psi_{\alpha\beta}z_\alpha z_\beta
   +2\tau\kappa\int\psi_\beta\,\partial_\beta(|Dz|^2)\\
 &=4\tau\kappa\int\psi_{\alpha\beta}z_\alpha z_\beta
   -2\tau\kappa\int(\Delta_\theta\psi)|Dz|^2 .
\end{align*}
Here \(2z_\alpha z_{\alpha\beta}=\partial_\beta(|Dz|^2)\), and the
last line follows by integrating by parts with \(F=D\psi\) and
\(w=|Dz|^2\). For the second term, differentiating the product
\((\Delta_\theta\psi)z\) gives
\[
\begin{aligned}
 -2\tau\kappa\int(\Delta_\theta z)(\Delta_\theta\psi)z
 &=2\tau\kappa\int z_\alpha\,\partial_\alpha
                    \bigl((\Delta_\theta\psi)z\bigr)\\
 &=2\tau\kappa\int(\Delta_\theta\psi)|Dz|^2
   +2\tau\kappa\int z z_\alpha\,\partial_\alpha\Delta_\theta\psi .
\end{aligned}
\]
The two integrals of \((\Delta_\theta\psi)|Dz|^2\) cancel.
Since \(\psi_{\alpha\beta}z_\alpha z_\beta\ge\sigma_1|Dz|^2\),
integrating in \(t\) gives at least \(4\tau\kappa\sigma_1\|Dz\|_2^2\)
from the first remaining term. For the other term, Young's inequality
and \(\|D\Delta_\theta\psi\|_\infty\le C(n)M\) give
\[
 2\tau\kappa\left|\int z z_\alpha\,\partial_\alpha\Delta_\theta\psi\right|
 \le \tau\kappa\sigma_1\|Dz\|_2^2+C\tau\kappa\|z\|_2^2 .
\]
This calculation uses three derivatives of \(\psi\).

\smallskip\noindent\emph{The full cross term.}
Return to general \(a\). All integrals below are over \(J\times\omega\)
with measure \(dt\,d\theta\). Write
\[
 Y_i=a_{ik}z_k,\qquad X_j=a_{jk}\varphi_k,\qquad
 E=a_{ik}z_i z_k,\qquad d=\Delta\varphi .
\]
To compute \(2\langle Sz,Tz\rangle_2\), first integrate \(\diver Y\)
against \(X\cdot\nabla z\). Moving the derivative onto the product gives
\[
\begin{aligned}
 -4\tau\int(\diver Y)(X\cdot\nabla z)
 &=4\tau\int Y_i\,\partial_i(X_j z_j)\\
 &=4\tau\int Y_i(\partial_iX_j)z_j
   +4\tau\int X_jY_i z_{ij}.
\end{aligned}
\]
To remove the second derivatives of \(z\), differentiate \(E\).
Since \(a_{ik}=a_{ki}\) and \(z_{ij}=z_{ji}\), we have
\[
\begin{aligned}
 \partial_j E
 &=(\partial_j a_{ik})z_i z_k+a_{ik}z_{ij}z_k+a_{ik}z_i z_{kj}\\
 &=(\partial_j a_{ik})z_i z_k+2Y_i z_{ij}.
\end{aligned}
\]
In the last line we interchanged \(i\) and \(k\) in the last summand.
Substitution followed by integration by parts with \(F=X\) and \(w=E\)
now gives
\[
\begin{aligned}
 4\tau\int X_jY_i z_{ij}
 &=2\tau\int X_j\,\partial_j E
   -2\tau\int X_j(\partial_j a_{ik})z_i z_k\\
 &=-2\tau\int(\diver X)E
   -2\tau\int X_j(\partial_j a_{ik})z_i z_k .
\end{aligned}
\]
There is no boundary term because \(E\) vanishes near the boundary.
For the other multiplier \(-\tau d z\), we obtain
\[
\begin{aligned}
 -2\tau\int(\diver Y)d\,z
 &=2\tau\int Y_i\,\partial_i(d\,z)\\
 &=2\tau\int d\,E+2\tau\int zY_i\,\partial_i d .
\end{aligned}
\]
Finally, the two products involving \(\tau^2 qz\) are combined using
\(2zz_j=\partial_j(z^2)\). Integrating by parts with \(F=qX\) gives
\[
\begin{aligned}
 2\tau^2\int qz\,Tz
 &=-2\tau^3\int qX_j\,\partial_j(z^2)-2\tau^3\int d\,q z^2\\
 &=2\tau^3\int\bigl(\diver(qX)-d\,q\bigr)z^2\\
 &=2\tau^3\int\bigl[X_j\,\partial_j q+(\diver X-d)q\bigr]z^2 .
\end{aligned}
\]
Adding the four products and collecting the terms containing \(E\)
yields
\begin{equation}\label{eq:carleman-cylinder-identity}
\begin{aligned}
 2\langle Sz,Tz\rangle_2
 ={}&4\tau\int Y_i(\partial_iX_j)z_j\\
 &-2\tau\int\bigl[(\diver X-d)E+X_j(\partial_j a_{ik})z_i z_k\bigr]\\
 &+2\tau^3\int\bigl[X_j\,\partial_j q+(\diver X-d)q\bigr]z^2\\
 &+2\tau\int zY_i\,\partial_i d .
\end{aligned}
\end{equation}

To estimate these integrals, write \(a=I+B\). We take
\(\kappa_0,c_0\) small enough that \(\kappa,\epsilon,\eta\le1\)
and \(a\) is uniformly positive definite. In the coordinates above,
\[
 X_j=\varphi_j+B_{jk}\varphi_k,\qquad
 q=|\nabla\varphi|^2+B_{ik}\varphi_i\varphi_k .
\]
Since \(\|B\|_{W^{1,\infty}}\le C(n)\eta\) and the first two derivatives
of \(\varphi\) are bounded, the product rule gives
\[
 \partial_i X_j=\varphi_{ij}+O(\eta),\qquad
 \diver X=d+O(\eta),\qquad
 \partial_j q=2\varphi_i\varphi_{ij}+O(\eta).
\]
Also \(Y_i=z_i+O(\eta|\nabla z|)\) and \(|\partial_j a_{ik}|\le C\eta\).
Thus the sum of the first three lines on the right of
\eqref{eq:carleman-cylinder-identity} differs from
\[
 4\tau\int\varphi_{ij}z_i z_j
 +4\tau^3\int\varphi_{ij}\varphi_i\varphi_j z^2
\]
by at most \(C\eta(\tau\|\nabla z\|_2^2+\tau^3\|z\|_2^2)\).
Since \(\varphi=-t-\epsilon t^2+\kappa\psi(\theta)\), we have
\(\varphi_{00}=-2\epsilon\), \(\varphi_{0\alpha}=0\), and
\(\varphi_{\alpha\beta}=\kappa\psi_{\alpha\beta}\). It follows that
\begin{align*}
 \varphi_{ij}z_i z_j
 &=-2\epsilon|\partial_t z|^2
    +\kappa\psi_{\alpha\beta}z_\alpha z_\beta
 \ge -2\epsilon|\partial_t z|^2+\kappa\sigma_1|Dz|^2,\\
 \varphi_{ij}\varphi_i\varphi_j
 &=-2\epsilon p^2
    +\kappa^3\psi_{\alpha\beta}\psi_\alpha\psi_\beta
 \ge -2\epsilon p^2 .
\end{align*}
The factor \(\kappa^3\) comes from one factor of \(\kappa\) in
\(\varphi_{\alpha\beta}\) and one in each of \(\varphi_\alpha\)
and \(\varphi_\beta\). One can also see it directly when \(a=I\).
In that case \(q=p^2+\kappa^2|D\psi|^2\), so
\[
 \partial_\alpha q=2\kappa^2\psi_\beta\psi_{\alpha\beta},
 \qquad
 \kappa\psi_\alpha\,\partial_\alpha q
 =2\kappa^3\psi_{\alpha\beta}\psi_\alpha\psi_\beta .
\]
This angular contribution is nonnegative and can vanish where
\(D\psi=0\). We recover the \(\tau^3\|z\|_2^2\) term below from \(S\).
For the last integral in \eqref{eq:carleman-cylinder-identity}, use
\(\|\nabla d\|_\infty\le C\kappa\) and Young's inequality to bound its
absolute value by
\(\kappa\sigma_1\tau\|\nabla z\|_2^2+C\kappa\tau\|z\|_2^2\).
Combining these estimates and using \(\epsilon+\eta\le c_0\kappa\sigma_1\)
with \(c_0\) small gives
\begin{align}
 2\langle Sz,Tz\rangle_2\ge{}&
 c_1\kappa\sigma_1\tau\|\nabla_\theta z\|_2^2
 -C\kappa\sigma_1\tau\|\partial_t z\|_2^2 \notag\\
 &-C(\epsilon+\eta)\tau^3\|z\|_2^2-C\kappa\tau\|z\|_2^2 .
 \label{eq:carleman-cylinder-cross}
\end{align}
\smallskip\noindent\emph{Radial derivative and mass.}
Put \(\vartheta=\kappa\sigma_1\) and \(\widetilde T=T+\gamma\vartheta\tau I\), where
\(\gamma>0\) is a small constant. Since \(z\) is compactly supported,
\[
 \int z\,\diver(a\nabla z)=-\int z_i a_{ij}z_j .
\]
Thus the extra term in the product is
\[
\begin{aligned}
 2\langle Sz,\widetilde Tz\rangle_2-2\langle Sz,Tz\rangle_2
 &=2\gamma\vartheta\tau\int z\,Sz\\
 &=2\gamma\vartheta\tau^3\int qz^2-2\gamma\vartheta\tau\int a_{ij}z_i z_j .
\end{aligned}
\]
Uniform ellipticity and \(|p|\ge3/4\) give \(q\ge c_4>0\).
Choose \(\gamma\) small enough to retain half of the positive angular
term in \eqref{eq:carleman-cylinder-cross}. Then take \(c_0\) small and
\(\tau\) large so that \(C(\epsilon+\eta)\tau^3+C\kappa\tau
\le\gamma c_4\vartheta\tau^3\). We obtain, with \(c_*>0\),
\[
 2\langle Sz,\widetilde Tz\rangle_2
 \ge c_*\vartheta\tau\|Dz\|_2^2-C\vartheta\tau\|\partial_t z\|_2^2
       +c_*\vartheta\tau^3\|z\|_2^2 .
\]
Write \(X=X_t\partial_t+X_\theta\). Since \(X_t=p+O(\eta)\) and
\(X_\theta=\kappa D\psi+O(\eta)\), we have \(|X_t|\ge1/2\) and
\(|X_\theta|\le C(\kappa+\eta)\). The formula for \(\widetilde T\) gives
\[
 X_t\partial_t z=-\frac{\widetilde Tz}{2\tau}
                   -\langle X_\theta,Dz\rangle-\tfrac12(d-\gamma\vartheta)z.
\]
Squaring and integrating, with \(d-\gamma\vartheta\) bounded, yields
\begin{equation}\label{eq:carleman-cylinder-radial}
 \|\partial_t z\|_2^2
 \le C\tau^{-2}\|\widetilde Tz\|_2^2
       +C(\kappa+\eta)^2\|Dz\|_2^2+C\|z\|_2^2 .
\end{equation}
Multiply by \((C+1)\vartheta\tau\), with \(C\) from the cross-term bound.
Decreasing \(\kappa_0\) and increasing \(\tau_0\) now give
\[
 (C+1)\vartheta\tau\|\partial_t z\|_2^2
 \le \tfrac12\|\widetilde Tz\|_2^2
      +\tfrac12 c_*\vartheta\tau\|Dz\|_2^2+\tfrac12 c_*\vartheta\tau^3\|z\|_2^2 .
\]
Inserting this bound in the expansion of \(\|(S+\widetilde T)z\|_2^2\)
leaves \(\vartheta\tau\|\partial_t z\|_2^2\),
\(\tfrac12 c_*\vartheta\tau\|Dz\|_2^2\), and
\(\tfrac12 c_*\vartheta\tau^3\|z\|_2^2\). Thus
\begin{equation}\label{eq:carleman-cylinder-principal}
 \tau\|\nabla z\|_2^2+\tau^3\|z\|_2^2\le C\|(S+\widetilde T)z\|_2^2.
\end{equation}
The remainder in \eqref{eq:carleman-conjugation} now also includes
\(-\gamma\vartheta\tau z\). Its squared norm is at most
\(C(\|\nabla z\|_2^2+\tau^2\|z\|_2^2)\), which is \(C/\tau\) times
the left side of \eqref{eq:carleman-cylinder-principal}. Increasing
\(\tau_0\) absorbs this remainder and proves \eqref{eq:carleman-cylinder}.
All terms in \eqref{eq:carleman-cylinder-identity} use at most one weak
derivative of \(a\). Pulling \eqref{eq:carleman-cylinder} back to the
sector gives \eqref{eq:carleman-euclidean}. On a compact neighborhood
of the support all radial weights are bounded, and \(P\) is continuous
from \(W^{2,2}\) to \(L^2\) there. Approximation by smooth compactly
supported functions therefore proves the estimate for the stated class.
\end{proof}

\appendix
\section{Frequency function}\label{sec:frequency}
For completeness, we derive the almost monotonicity of the frequency
function and the height estimates used in the proof of
Theorem~\ref{thm:main}.

For \(p\in B_4\), put
\begin{equation}\label{eq:coordinates}
 \begin{gathered}
 J_p=A(p)^{1/2},\qquad u_p(y)=u(p+J_p y)-u(p),\\
 A_p(y)=J_p^{-1}A(p+J_p y)J_p^{-1},\qquad
 \mu_p(y)=|y|^{-2}\langle A_p(y)y,y\rangle \quad (y\ne0).
 \end{gathered}
\end{equation}
Since \(A_p(0)=I\), we set \(\mu_p(0)=1\) by continuity.
The function \(u_p\) satisfies \(\diver(A_p\nabla u_p)=0\) in
\(\{y:p+J_p y\in B_5\}\).
For a nonconstant solution and \(r>0\) with
\(p+J_p\overline B_r\subset B_4\), define
\begin{equation}\label{eq:frequency}
 \begin{gathered}
 I(p,r)=\int_{B_r}\langle A_p\nabla u_p,\nabla u_p\rangle\,dy,\qquad
 H(p,r)=r^{1-n}\int_{\partial B_r}\mu_p u_p^2\,dS,\\
 N(p,r)=\frac{r^{2-n}I(p,r)}{H(p,r)} .
 \end{gathered}
\end{equation}
The maximum principle and unique continuation \cite{GL} give
\(H(p,r)>0\) and \(I(p,r)>0\).
We call \(H(p,r)\) in \eqref{eq:frequency} the \emph{height} of \(u\)
at \(p\) and scale \(r\).



Fix \(p\). On every compact interval of admissible positive radii,
\(I(p,\cdot)\) is absolutely continuous by the coarea formula. Writing
\(y=r\theta\) in the surface integral gives
\[
 H(p,r)=\int_{\mathbb S^{n-1}}
 \langle A_p(r\theta)\theta,\theta\rangle\,u_p(r\theta)^2\,d\theta .
\]
Since \(A_p\) is Lipschitz and \(u_p\) is \(C^1\), the integrand is
Lipschitz in \(r\) on this interval, uniformly in \(\theta\).
Thus \(H(p,\cdot)\) is locally Lipschitz. Both \(I\) and \(H\) have
positive minima on the interval, so \(N\), \(\log H\), and \(\log N\)
are locally absolutely continuous in \(r\).

For sufficiently small \(r\), with \(C\) depending only on \(n,\lambda,L\),
\begin{equation}\label{eq:identities}
 \frac{d}{dr}\log H(p,r)=\frac{2N(p,r)}r+O(1),\qquad
 \frac{d}{dr}\bigl(e^{Cr}N(p,r)\bigr)\ge0
 \quad\text{for a.e. }r.
\end{equation}
To verify \eqref{eq:identities}, let \(\nu=y/r\) on \(\partial B_r\)
and \(Z=A_p y/\mu_p\). By \eqref{eq:coordinates},
\[
 Z\cdot\nu=r,\qquad
 Z\cdot\nabla u_p=\frac{r\,A_p\nabla u_p\cdot\nu}{\mu_p}
 \quad\text{on }\partial B_r,\qquad
 \nabla Z=I+O(|y|).
\]
We derive the energy identity by integrating the equation against
\(Z\cdot\nabla u_p\). For this calculation write \(w=u_p\),
\(b_{ij}=(A_p)_{ij}\), \(w_i=\partial_i w\),
\(F_i=b_{ij}w_j\), and \(e=b_{ij}w_iw_j\). Since \(\partial_iF_i=0\),
integration by parts gives
\[
\begin{aligned}
 2\int_{\partial B_r}(Z_k w_k)F\cdot\nu\,dS
 &=2\int_{B_r} F_i\,\partial_i(Z_k w_k)\,dy\\
 &=2\int_{B_r} F_i(\partial_i Z_k)w_k\,dy
   +2\int_{B_r}Z_k F_i\,\partial_i\partial_k w\,dy .
\end{aligned}
\]
By symmetry of \(b_{ij}\), differentiating \(e\) gives
\(2F_i\,\partial_i\partial_k w=\partial_k e-(\partial_k b_{ij})w_iw_j\).
For the term with \(\partial_k e\), a second integration by parts gives
\[
 \int_{B_r} Z_k\,\partial_k e\,dy
 =r\int_{\partial B_r}e\,dS-\int_{B_r}(\diver Z)e\,dy .
\]
Here \(\int_{\partial B_r}e\,dS=\partial_r I(p,r)\) for a.e. \(r\).
Since \(\partial_i Z_k=\delta_{ik}+O(r)\), \(\diver Z=n+O(r)\)
and \(|Z||\nabla A_p|\le Cr\) in \(B_r\), the remaining volume terms
sum to \((2-n)I(p,r)+O(r)I(p,r)\) by ellipticity. Substituting the
boundary value of \(Z\cdot\nabla u_p\) and rearranging gives
\begin{equation}\label{eq:rellich}
 r\,\partial_r I(p,r)
 =(n-2+O(r))I(p,r)
    +2r\int_{\partial B_r}\frac{(A_p\nabla u_p\cdot\nu)^2}{\mu_p}\,dS .
\end{equation}
Integrating \(\partial_i F_i=0\) against \(w\) likewise gives
\(\int_{B_r}F_i w_i\,dy=\int_{\partial B_r}w F\cdot\nu\,dS\), that is,
\begin{equation}\label{eq:flux}
 I(p,r)=\int_{\partial B_r}u_p A_p\nabla u_p\cdot\nu\,dS .
\end{equation}
To differentiate the height, set \(T=A_p\nu-\mu_p\nu\). Since
\(T\cdot\nu=0\), we have
\[
 2\mu_pu_p\partial_\nu u_p
 =2u_p A_p\nabla u_p\cdot\nu-T\cdot\nabla_{\partial B_r}(u_p^2).
\]
The sphere has no boundary, so integrating the last term by parts gives
\[
 -\int_{\partial B_r}T\cdot\nabla_{\partial B_r}(u_p^2)\,dS
 =\int_{\partial B_r}u_p^2\diver_{\partial B_r}T\,dS .
\]
Differentiating \eqref{eq:frequency} at fixed direction and using
\eqref{eq:flux}, we obtain
\begin{align}
 \partial_r H(p,r)
 &=r^{1-n}\int_{\partial B_r}
     \bigl(2\mu_pu_p\partial_\nu u_p+u_p^2\partial_\nu\mu_p\bigr)\,dS
     \notag\\
 &=2r^{1-n}I(p,r)
  +r^{1-n}\int_{\partial B_r}u_p^2
    \bigl(\partial_\nu\mu_p+
          \diver_{\partial B_r}(A_p\nu-\mu_p\nu)\bigr)\,dS .
 \label{eq:height-derivative}
\end{align}
To bound the last integral, put \(B=A_p-I\). Since \(B(0)=0\),
we have \(|B(y)|\le Cr\) on \(\partial B_r\). The vector \(\nu\)
is constant along rays, so \(|\partial_\nu\mu_p|\le C\).
For the tangential term, write \(T=(I-\nu\otimes\nu)B\nu\).
Differentiating \(\nu\) tangentially costs a factor \(1/r\), hence
\[
 |\diver_{\partial B_r}T|
 \le C\bigl(|\nabla B|+r^{-1}|B|\bigr)\le C .
\]
By ellipticity the last integral in \eqref{eq:height-derivative},
including its factor \(r^{1-n}\), is therefore \(O(H(p,r))\).
This proves the first identity in \eqref{eq:identities}.
By \eqref{eq:frequency}, \eqref{eq:rellich}, and \eqref{eq:height-derivative},
\[
 \partial_r\log N(p,r)
 = \frac{2}{I(p,r)}
       \int_{\partial B_r}\frac{(A_p\nabla u_p\cdot\nu)^2}{\mu_p}\,dS
   -\frac{2N(p,r)}r+O(1)\ge -C,
\]
where the inequality follows from Cauchy--Schwarz in \eqref{eq:flux}. These integrations by parts hold for Lipschitz \(A\) by local \(H^2\) regularity.

Since \(e^{Cr}N(p,r)\) is locally absolutely continuous in \(r\),
its nonnegative derivative almost everywhere implies that it is
nondecreasing on the whole interval of admissible small radii.
Likewise, absolute continuity of \(\log H(p,\cdot)\) allows us to
integrate the first identity in \eqref{eq:identities} for every
pair \(0<t<r\) in this interval. We obtain
\begin{equation}\label{eq:height-growth}
 e^{-C(r-t)}
 \le
 \frac{H(p,r)}{H(p,t)}
    \exp\left(-2\int_t^r N(p,s)\,\frac{ds}{s}\right)
 \le e^{C(r-t)} .
\end{equation}
In particular, \(N\ge0\) and \eqref{eq:height-growth} give
\[
 \int_{B_r}|u_p|^2\,dy
 \le C\int_0^r t^{n-1}H(p,t)\,dt
 \le Cr^nH(p,r).
\]
Applying the interior estimate \cite[\S3.4]{HL} on balls of radius \(d/2\) yields
\begin{equation}\label{eq:interior}
 \sup_{B_{r-d}}\bigl(|u_p|+d|\nabla u_p|\bigr)
 \le C(r/d)^{n/2}H(p,r)^{1/2},\qquad 0<d<r.
\end{equation}

\section{Two compactness arguments for the frequency}\label{app:compactness}

Both arguments use the coordinates of \eqref{eq:coordinates}. At a
center \(x\) and scale \(r\), set
\[
 v(y)=\frac{u_x(ry)}{K_x(r)},\qquad B(y)=A_x(ry).
\]
Then \(v(0)=0\), \(\diver(B\nabla v)=0\), and \(B(0)=I\).
Denote the height and frequency of \(v\) with coefficient \(B\)
by \(H_v,N_v\). A change of variables in \eqref{eq:frequency} gives
\begin{equation}\label{eq:rescaled-heights}
 H_v(0,t)=\frac{H(x,rt)}{H(x,r)},\qquad N_v(0,t)=N(x,rt).
\end{equation}
In particular \(H_v(0,1)=1\). The ellipticity bounds are uniform and
\(\operatorname{Lip}(B)\le C Lr\). For a sequence \(r_j\to0\), the
rescaled coefficients therefore converge to \(I\) uniformly on each
fixed ball in the rescaled domains. A uniform height bound on a
concentric sphere gives a uniform bound for the functions on smaller
balls by \eqref{eq:interior}. The interior \(C^{1,\alpha}\) estimate
for divergence-form equations with uniformly \(C^{0,\alpha}\)
coefficients \cite{HL}, applied for instance with \(\alpha=1/2\),
then gives compactness in \(C^1\) on still smaller closed balls.
Passing to the limit in the weak equation gives a harmonic function.

\begin{proof}[Proof of Corollary~\ref{cor:threshold}]
\hypertarget{proof-threshold}{Fix} \(\sigma>0\). By
Lemma~\ref{lem:flat}, there is a threshold \(L_*\ge2\), increased
to \(2\) if necessary, such that the conclusion holds for every
\(\Lambda\ge L_*\) with one choice of \(a_1,h_0,\delta\).
It remains to obtain a uniform choice for \(3/2\le\Lambda\le L_*\).

\smallskip\noindent\emph{1. Rescaling at one vertex.}
Suppose no such choice exists for this bounded range. For each
integer \(j\ge3\), take \(a_1=j\), \(h_0=j^{-2}\) and \(\delta=1/j\).
The failure of the conclusion gives a nonconstant solution \(u^{(j)}\)
with coefficient matrix \(A^{(j)}\), a scale \(0<h_j\le j^{-2}\),
vertices \(p_{0,j},\ldots,p_{n-1,j}\) satisfying \eqref{eq:simplex}
and \eqref{eq:simplex-balls}, and a number
\(\Lambda_j\in[3/2,L_*]\) such that
\begin{equation}\label{eq:bounded-pinch}
 (1-1/j)\Lambda_j\le N_j(p_{i,j},h_j t)\le\Lambda_j
 \quad (0\le i\le n-1,\ 1\le t\le j).
\end{equation}
Here \(N_j\) is the frequency of \(u^{(j)}\), and after passing to
a subsequence \(\Lambda_j\to d_0\in[3/2,L_*]\).

Rescale at \(p_{0,j}\) with \(r=h_j\), obtaining \(v_j\) on \(B_j\).
For each fixed \(R>1\) and \(j\) sufficiently large,
\eqref{eq:rescaled-heights}, \eqref{eq:height-growth}, and
\eqref{eq:bounded-pinch} give
\[
 H_{v_j}(0,R)^{1/2}\le e^{Ch_j(R-1)}R^{L_*}.
\]
The compactness just described and a diagonal subsequence give
\(v_j\to v\) in \(C^1_{\mathrm{loc}}(\mathbb R^n)\), where \(v\) is
harmonic, \(v(0)=0\), and \(\int_{\partial B_1}v^2\,dS=1\).
In particular, \(v\) is nonconstant.

\smallskip\noindent\emph{2. Passing to the limit at every vertex.}
Write \(J_{i,j}=A^{(j)}(p_{i,j})^{1/2}\)
and set
\[
 b_{i,j}=h_j^{-1}J_{0,j}^{-1}(p_{i,j}-p_{0,j}),\qquad
 S_{i,j}=J_{0,j}^{-1}J_{i,j}.
\]
The vectors \(b_{i,j}\) are bounded, and \(S_{i,j}\to I\) by the
Lipschitz bound and continuity of the positive matrix square root.
After passage to a subsequence, \(b_{i,j}\to b_i\), with \(b_0=0\).
The limiting simplex has \((n-1)\)-volume at least
\(\lambda^{(n-1)/2}\sigma\), since \(J_{0,j}^{-1}\) stretches every
vector by at least \(\sqrt\lambda\). Hence \(b_1,\ldots,b_{n-1}\)
are independent.

In the coordinates at the \(i\)-th vertex the centered functions are
\[
 v_j(b_{i,j}+S_{i,j}y)-v_j(b_{i,j})
 =\frac{u^{(j)}(p_{i,j}+h_jJ_{i,j}y)-u^{(j)}(p_{i,j})}
        {H_j(p_{0,j},h_j)^{1/2}},
\]
where \(H_j\) denotes the height of \(u^{(j)}\).
With coefficient \((A^{(j)})_{p_{i,j}}(h_j y)\), their frequency at
radius \(t\) is exactly \(N_j(p_{i,j},h_j t)\), since the constant
normalization cancels. The functions converge locally in \(C^1\) to
\(v(b_i+y)-v(b_i)\), and the coefficients converge to \(I\).
Thus both the energy and the height at each fixed \(t\in(1,2)\)
converge. The limiting height is positive since \(v\) is nonconstant
and harmonic. Passing to the limit in \eqref{eq:bounded-pinch} gives
\[
 N_v(b_i,t)=d_0 \qquad(1<t<2,\ 0\le i\le n-1).
\]

\smallskip\noindent\emph{3. Rigidity of the harmonic limit.}
Fix \(i\) and write \(w(y)=v(b_i+y)-v(b_i)\) and
\(N(t)=N_v(b_i,t)\). For the identity matrix the error terms in
\eqref{eq:rellich} and \eqref{eq:height-derivative} vanish. Using
\eqref{eq:flux} to complete the square gives
\[
 N'(t)=\frac{2t}{\int_{\partial B_t}w^2\,dS}
       \int_{\partial B_t}
       \left(\partial_\nu w-\frac{N(t)}{t}w\right)^2\,dS .
\]
Since \(N'(t)=0\) on \((1,2)\), we have
\((y-b_i)\cdot\nabla v(y)=d_0(v(y)-v(b_i))\) on
\(1<|y-b_i|<2\). Both sides are real analytic, so the equality holds
on all of \(\mathbb R^n\). Differentiating the identity for \(i=0\)
at the origin gives \((1-d_0)\nabla v(0)=0\), hence \(\nabla v(0)=0\).
Subtracting the identities at \(0\) and \(b_i\) now gives
\[
 b_i\cdot\nabla v(y)=d_0\bigl(v(b_i)-v(0)\bigr)=0 ,
\]
where the last equality follows by setting \(y=0\). Thus \(v\) depends
only on the coordinate normal to the span of the \(n-1\) edges.
Harmonicity makes it affine in that coordinate, and \(\nabla v(0)=0\)
then makes it constant. This contradicts \(v(0)=0\) and
\(\int_{\partial B_1}v^2\,dS=1\), proving the assertion for
\(3/2\le\Lambda\le L_*\).

\smallskip\noindent\emph{4. One choice of constants for both ranges.}
Write \((a_1^{(1)},h_0^{(1)},\delta^{(1)})\) for the constants on
\([3/2,L_*]\) and \((a_1^{(2)},h_0^{(2)},\delta^{(2)})\) for those
on \([L_*,\infty)\). Set
\[
 a_1=\max_{i=1,2}a_1^{(i)},\qquad
 h_0=\min_{i=1,2}h_0^{(i)},\qquad
 \delta=\min_{i=1,2}\delta^{(i)} .
\]
Given \(\Lambda\ge3/2\), choose \(i\) for the range containing
\(\Lambda\). Since \(h\le h_0^{(i)}\) and
\([h,a_1^{(i)}h]\subset[h,a_1h]\), both the containment condition
and the upper frequency bound hold on the required interval.
We therefore obtain a vertex \(p_{i_*}\) and a radius
\(r_*\in[h,a_1^{(i)}h]\) such that
\[
 N(p_{i_*},r_*)<(1-\delta^{(i)})\Lambda
                  \le (1-\delta)\Lambda .
\]
Since \(L_*\) itself depends only on \(n,\lambda,L,\sigma\), so do
the three constants. This proves the corollary with \(\Lambda_0=3/2\).
\end{proof}

\begin{lemma}[Gradient bound at the stopping scale]\label{lem:low-gradient}
There exist \(r_{\mathrm{low}},c_{\mathrm{low}}>0\), depending only on
\(n,\lambda,L\), with the following property. Let \(u\) be a nonconstant
solution of \eqref{eq:equation}, and suppose that \(x\in B_4\),
\(0<r\le r_{\mathrm{low}}\), and \(x+J_x\overline B_r\subset B_4\).
If \(N(x,r)\le 3/2\), then
\[
 |\nabla u(x)|\ge c_{\mathrm{low}}\,\frac{H(x,r)^{1/2}}{r}.
\]
\end{lemma}

\begin{proof}
Suppose the assertion fails. Taking both candidate constants equal to
\(1/j\), we obtain nonconstant solutions \(u^{(j)}\) with coefficient
matrices \(A^{(j)}\) satisfying the same bounds in \eqref{eq:equation},
centers \(x_j\), and admissible radii \(0<r_j\le 1/j\) such that
\[
 N_j(x_j,r_j)\le\tfrac32,\qquad
 \frac{r_j|\nabla u^{(j)}(x_j)|}{H_j(x_j,r_j)^{1/2}}<\frac1j .
\]
Here \(H_j\) and \(N_j\) denote the height and frequency of \(u^{(j)}\).
Put \(J_j=A^{(j)}(x_j)^{1/2}\) and rescale on \(B_1\) by setting
\[
 v_j(y)=\frac{u^{(j)}(x_j+r_jJ_jy)-u^{(j)}(x_j)}
                   {H_j(x_j,r_j)^{1/2}} .
\]
By \eqref{eq:rescaled-heights}, \(H_{v_j}(0,1)=1\). The compactness
argument at the beginning of this appendix gives, after passage to a
subsequence, \(v_j\to v\) in \(C^1_{\mathrm{loc}}(B_1)\) for a harmonic
function \(v\). Since \(v_j(0)=0\) and
\[
 |\nabla v_j(0)|
 =\frac{r_j|J_j\nabla u^{(j)}(x_j)|}{H_j(x_j,r_j)^{1/2}}
 \le\frac{1}{j\sqrt\lambda},
\]
we have \(v(0)=0\) and \(\nabla v(0)=0\).

To obtain a lower bound for the height of \(v\), we must work on
spheres strictly inside \(B_1\), where the convergence is uniform.
Fix \(0<t<1\). For all sufficiently large \(j\), the monotonicity in
\eqref{eq:identities} gives, for \(r_jt\le s\le r_j\),
\[
 N_j(x_j,s)\le e^{C_0(r_j-s)}N_j(x_j,r_j)
             \le\tfrac32 e^{C_0r_j}.
\]
Using \eqref{eq:rescaled-heights} and \eqref{eq:height-growth}, we get
\[
 \begin{aligned}
 \log\frac{1}{H_{v_j}(0,t)^{1/2}}
 &=\frac12\log\frac{H_j(x_j,r_j)}{H_j(x_j,r_jt)}\\
 &\le \int_{r_jt}^{r_j}N_j(x_j,s)\,\frac{ds}{s}+Cr_j(1-t)\\
 &\le \tfrac32 e^{C_0r_j}\log(1/t)+Cr_j(1-t).
 \end{aligned}
\]
Exponentiating yields
\[
 H_{v_j}(0,t)^{1/2}\ge e^{-Cr_j(1-t)}\,t^{(3/2)e^{C_0r_j}}.
\]
The rescaled coefficient matrices converge to \(I\), so the weights
in the height integrals converge uniformly to \(1\) on \(\partial B_t\).
Passing to the limit gives
\[
 \left(\int_{\mathbb S^{n-1}}|v(t\theta)|^2\,d\theta\right)^{1/2}
 \ge t^{3/2}\qquad(0<t<1).
\]
On the other hand, Taylor's formula at the origin gives
\(|v(t\theta)|\le C_v t^2\) for \(0<t\le1/2\), uniformly in \(\theta\),
because both the constant and linear terms vanish. Comparing the two
bounds and dividing by \(t^{3/2}\) gives
\(1\le C_v|\mathbb S^{n-1}|^{1/2}t^{1/2}\), a contradiction as
\(t\downarrow0\). This proves \eqref{eq:low-gradient}.
\end{proof}

\section*{Acknowledgments}
We used ChatGPT 6.2 Astra to explore possible approaches to the proofs.
We developed, carefully verified, and rewrote all the mathematical
arguments. We take full responsibility for the content of this paper.

\enlargethispage*{2.75\baselineskip}


\begin{thebibliography}{99}

\bibitem{Fo}
B. Foster,
\href{https://doi.org/10.1007/s00526-025-03053-y}{\emph{Results on gradients of harmonic functions on Lipschitz surfaces}},
Calc. Var. Partial Differential Equations \textbf{64} (2025), Paper No.~199.

\bibitem{FG}
B. Foster and J. M. Gallegos,
\emph{Propagation of smallness near codimension two for gradients of harmonic functions},
\href{https://arxiv.org/abs/2508.21214}{arXiv:2508.21214} (2025).

\bibitem{GL}
N. Garofalo and F.-H. Lin,
\emph{Monotonicity properties of variational integrals, \(A_p\) weights and unique continuation},
Indiana Univ. Math. J. \textbf{35} (1986), 245--268.

\bibitem{HL}
Q. Han and F. Lin,
\emph{Elliptic Partial Differential Equations}, 2nd ed.,
Courant Lecture Notes in Mathematics, vol. 1,
Courant Institute of Mathematical Sciences and American Mathematical Society, 2011.

\bibitem{HHHN}
R. Hardt, M. Hoffmann-Ostenhof, T. Hoffmann-Ostenhof, and N. Nadirashvili,
\href{https://doi.org/10.4310/jdg/1214425070}{\emph{Critical sets of solutions to elliptic equations}},
J. Differential Geom. \textbf{51} (1999), 359--373.

\bibitem{Lo}
A. Logunov,
\emph{Nodal sets of Laplace eigenfunctions: polynomial upper estimates of the Hausdorff measure},
Ann. of Math. (2) \textbf{187} (2018), 221--239.

\bibitem{LM}
A. Logunov and E. Malinnikova,
\emph{Quantitative propagation of smallness for solutions of elliptic equations},
Proceedings of the International Congress of Mathematicians, Rio de Janeiro, 2018,
\href{https://arxiv.org/abs/1711.10076}{arXiv:1711.10076}.

\bibitem{Mal}
E. Malinnikova,
\href{https://doi.org/10.1017/S0013091503000245}{\emph{Propagation of smallness for solutions of generalized Cauchy--Riemann systems}},
Proc. Edinb. Math. Soc. (2) \textbf{47} (2004), 191--204.

\bibitem{NV}
A. Naber and D. Valtorta,
\href{https://doi.org/10.1002/cpa.21708}{\emph{Volume estimates on the critical sets of solutions to elliptic PDEs}},
Comm. Pure Appl. Math. \textbf{70} (2017), no.~10, 1835--1897.
\href{https://arxiv.org/pdf/1403.4176}{arXiv:1403.4176}.

\bibitem{Nad}
N. S. Nadirashvili,
\href{https://www.mathnet.ru/eng/mzm5148}{\emph{Uniqueness and stability of continuation from a set to the domain of solution of an elliptic equation}},
Mat. Zametki \textbf{40} (1986), no.~2, 218--225, 287.

\bibitem{Ve}
S. Vessella,
\href{https://doi.org/10.1017/S0308210500000494}{\emph{Quantitative continuation from a measurable set of solutions of elliptic equations}},
Proc. Roy. Soc. Edinburgh Sect. A \textbf{130} (2000), 909--923.

\bibitem{YZ}
Y. Zhu,
\href{https://doi.org/10.3934/mine.2025001}{\emph{Propagation of smallness for solutions of elliptic equations in the plane}},
Math. Eng. \textbf{7} (2025), 1--12.

\end{thebibliography}
\end{document}